\documentclass[11pt]{amsart}
\usepackage{amsmath,amssymb,latexsym,soul,cite,mathrsfs,amsfonts}
\usepackage[mathscr]{eucal}
\usepackage{subfigure}
\usepackage{float}
\usepackage{caption}
\usepackage{xcolor}
\usepackage{color,enumitem,graphicx}
\usepackage[colorlinks=true,urlcolor=blue,
citecolor=red,linkcolor=blue,linktocpage,pdfpagelabels,
bookmarksnumbered,bookmarksopen]{hyperref}
\usepackage[english]{babel}
\usepackage{comment}
\usepackage[left=2.9cm,right=2.9cm,top=2.8cm,bottom=2.8cm]{geometry}
\allowdisplaybreaks

\usepackage[hyperpageref]{backref}
\usepackage[colorinlistoftodos]{todonotes}
\makeatletter
\providecommand\@dotsep{5}
\def\listtodoname{List of Todos}
\def\listoftodos{\@starttoc{tdo}\listtodoname}
\makeatother

\usepackage{verbatim} 

\numberwithin{equation}{section}

\newcommand{\RR}{\mathbb{R}}

\def\fp{-\Delta_p}
\def\fps{(-\Delta)^s_p}
\newtheorem{theorem}{Theorem}[section]
\newtheorem{prop}[theorem]{Proposition}
\newtheorem{lem}[theorem]{Lemma}
\newtheorem{cor}[theorem]{Corollary}
\newtheorem{rem}[theorem]{Remark}
\newtheorem{definition}{Definition}
\newcommand\restr[2]{{
		\left.\kern-\nulldelimiterspace 
		#1 
		\vphantom{\big|} 
		\right|_{#2} 
}}

\DeclareMathOperator{\dist}{dist}

\title[Critical Kirchhoff Problems with Mixed local-nonlocal Operator]{On Critical Kirchhoff Problems driven by the Quasilinear Mixed local-nonlocal Operator}

\author[Alessio Fiscella]{A. Fiscella}

\author[Ritabrata Jana]{Ritabrata Jana}

\author[Vinayak Mani Tripathi]{V. M. Tripathi}

\address[Alessio Fiscella]{\newline\indent
	Departamento de Matem\'atica
	\newline\indent 
	Universidade Estadual de Campinas, IMECC
	\newline\indent
	CEP 13083--859, Rua S\'ergio Buarque de Holanda 651, Campinas SP, Brazil}
\email{\href{mailto:fiscella@unicamp.br}{fiscella@unicamp.br}}

\address[ Ritabrata Jana]{\newline\indent
	Departamento de Matem\'atica
	\newline\indent 
	Universidade Estadual de Campinas, IMECC
	\newline\indent
	CEP 13083--859, Rua S\'ergio Buarque de Holanda 651, Campinas SP, Brazil}
\email{\href{mailto:rito@unicamp.br}{rito@unicamp.br}}

\address[Vinayak Mani Tripathi]{\newline\indent
	Department of Mathematics
	\newline\indent 
	Indian Institute of Science, Bangalore
	\newline\indent
	 Karnataka, India, 560012}

\email{\href{mailto:vinayakmanit@iisc.ac.in}{vinayakmanit@iisc.ac.in, vinayakmanitripathi71@gmail.com}}

\subjclass[2010]{Primary  
	35A01, 
	35A15, 
	35B33, 35R11
}
\keywords{Mixed local-nonlocal operators; Kirchhoff type problem; Critical nonlinearity; Nehari manifold}

\begin{document}

	\begin{abstract}
    
  In this paper, we study a Kirchhoff-type problem involving a quasilinear mixed local-nonlocal operator, together with a critical nonlinearity and a parameter-dependent subcritical perturbation. Our goal is to analyze the existence, multiplicity and nonexistence of the solutions, depending on the parameter and the growth of the perturbation. By combining variational and topological methods, we establish existence and multiplicity results in both the sublinear and superlinear regimes. We further prove the existence of global minimizers under suitable conditions and identify threshold values of the parameter that separate the existence and nonexistence of nontrivial solutions. To the best of our knowledge, all of our results are new even in the semilinear setting.
	\end{abstract}

	\maketitle
\tableofcontents	

	\section{Introduction}
In this work, we study the  following class of Kirchhoff problems governed by the mixed local-nonlocal operator
	\begin{equation}\label{p}	\tag{$P_{\lambda}$}
		\left\{
		\begin{aligned}
			M\left(\int_{\Omega}|\nabla u|^pdx+\int_{\mathbb{R}^{2N}}\frac{|u(x)-u(y)|^p}{|x-y|^{N+sp}}dxdy\right)\mathcal{L}_pu&= \lambda|u|^{q-2}u+|u|^{p^*-2}u \hspace{0.9cm} \mbox{in}\ \ \Omega, \\
			u&=0                                  \hspace{3cm}\mbox{on}\ \ \mathbb R^N\setminus \Omega,
		\end{aligned}
		\right.
	\end{equation}
	where $\Omega\subset\mathbb{R}^N$ is a bounded open set with smooth boundary, parameter $\lambda>0$, dimension $N>p$ and $q\in (1,p^*)$, where $p^*=\displaystyle{\frac{Np}{N-p}}$ is the critical Sobolev exponent. The operator $\mathcal{L}_pu:=-\Delta_pu+(-\Delta_p)^su$, with $s\in (0,1)$, is the mixed local-nonlocal operator, where $(-\Delta_p)^s$ denotes $p$-fractional Laplacian that is defined  up to normalization factors as below
	\[(-\Delta_p)^su=\lim_{\varepsilon\to 0^+}\int_{\mathbb{R}^{N}\setminus B_\varepsilon(x)}\frac{|u(x)-u(y)|^{p-2}(u(x)-u(y))}{|x-y|^{N+sp}}dy, \qquad x\in \mathbb{R}^N,\] for any $u\in C^\infty_0(\Omega)$. Concerning the term $M$ appearing in \eqref{p}, we consider the prototype defined as follows
	\begin{equation}\label{m}
		M(t)= a+bt^{\theta-1}, \mbox{ for }t\geq0, \mbox{with }a,b> 0 \mbox{ and } \theta>1,
	\end{equation}
	and the situation set as
		\begin{equation}\label{md}
		M(t)=t^{\theta-1}, \mbox{ for }t\geq0, \mbox{with } \theta>1.
	\end{equation}
Models \eqref{m} and \eqref{md} were proposed by Kirchhoff in \cite{kirchhoff} with $\theta=2$, for the following equation
\begin{equation}\label{StKP}
u_{tt}
-
M\left(\int_{\Omega} |\nabla u|^2\,dx\right)\Delta u
=
f(x,t,u)
\end{equation}
which represents a generalization of D’Alembert’s wave equation to describe the transversal oscillations of a stretched string. Lions \cite{Lions} proposed an abstract functional analysis framework, which drew attention to problem \eqref{StKP}. The physical motivation for this class of problems can also be found in \cite{AV}, where the authors have provided a model describing vibration phenomena in a string. In the case $M(0)=0$, like in \eqref{md}, equation \eqref{StKP} corresponds to a string with zero initial tension and is called the degenerate Kirchhoff equation and non-degenerate otherwise.

	In the past year, a lot of attention has been given to the stationary problem associated to \eqref{StKP}, that is
	\begin{align}\label{kpm}
		-M\left(\int_\Omega|\nabla u|^2 dx\right)\Delta u= f(x,u)
	\end{align}
	where $M$ is of the form \eqref{m} and \eqref{md}, while $u$ satisfies various boundary condition. The problem is called nonlocal due to the presence of the term $M\left(\int_\Omega|\nabla u|^2 dx\right)$, which implies that the problem \eqref{kpm} is no longer a pointwise identity. This behaviour leads to certain mathematical challenges, which makes studying this class of problems particularly interesting. For a comprehensive overview, we refer the interested reader to the recent survey \cite{PV}. Here, we mention only a few contributions that are closely related to the present work. In the local setting and for particular choices of \(M(\cdot)\), Naimen and his collaborators \cite{naimen,DSHD,Nai15} established existence and multiplicity results for critical Kirchhoff problems with subcritical perturbations via variational methods on the Nehari manifold, covering a broad range of growth conditions and dimensions. Moreover, Furtado et al. \cite{ZAMP} applied the Symmetric Mountain Pass Theorem to obtain arbitrarily many pairs of nontrivial solutions for large values of the perturbation parameter. More recently, Silva and Faraci \cite{FaraciSilva} investigated a Brézis--Nirenberg type Kirchhoff problem with critical growth in high dimensions, deriving existence, nonexistence, and multiplicity results through variational methods combined with fiber map analysis. This was further extended by Cunha et al. \cite{Cunha} to a more general perturbed critical \(p\)-Kirchhoff problem without restrictions on the dimension or on \(p\). In the nonlocal setting, we mention a few contributions on existence and multiplicity results obtained via variational methods; see, for instance, \cite{FANA,AFP15,BFL19,CP16} and related references. Recently, Appolloni et al. \cite{Appiloni} extended the Br\'ezis--Nirenberg problem to the fractional Kirchhoff setting.

We now focus on the case \(M(\cdot)\equiv 1\) in \eqref{p}, for which the associated operator is given by $\mathcal{L}_p u := -\Delta_p u + (-\Delta_p)^s u.$ This mixed operator has been extensively studied in recent years and naturally arises from the superposition of processes acting at different scales, such as classical random walks and L\'evy flights. Motivated by this interplay, a substantial body of work has been devoted to its qualitative and analytical properties. We refer to \cite{BM,AntoniniCozzi,CPDE} for results concerning maximum principles, eigenvalue problems, regularity, and related qualitative properties of solutions. Using variational and topological methods, a wide range of existence and multiplicity results have been established for equations of the type
\begin{equation}\label{eq:mixed}
\left\{
\begin{aligned}
-\Delta_p u + (-\Delta_p)^s u &= \lambda |u|^{q-2}u+|u|^{p^*-2}u && \text{in } \Omega,\\
u &= 0 && \text{in } \mathbb{R}^{N}\setminus\Omega.
\end{aligned}
\right.
\end{equation} 
For \(p=2\), the existence and nonexistence of positive solutions of \eqref{eq:mixed} were established in \cite{BNODEA}, with \(1<q<2^*\). Furthermore, in \cite{jdemixed}, the authors extended the classical Brezis--Nirenberg problem to the setting of mixed local--nonlocal operators. In particular, for \(p>1\) and \(1<q<p^*\), they partition the range of \(q\) into three distinct regimes and establish several existence and multiplicity results by combining variational methods with Krasnosel'skii genus and Lusternik--Schnirelman category theory. Their results generalize and complement classical contributions such as \cite{FBS,BNODEA,peral,PAO10,AD} in the framework of mixed local--nonlocal operators. Subsequently, these results have been further extended to a variety of mixed operators and more general classes of nonlinearities; see, for instance, \cite{BVABC,Dhanya} and the references therein for a comprehensive account.

However, the Kirchhoff problem associated with mixed local--nonlocal operators remains largely unexplored. In a recent work \cite{Opuscula}, the author investigated problem \eqref{p} in the case \(p=2\) with a concave--convex nonlinearity involving sign-changing weights. By employing a constrained minimization approach on the Nehari manifold, a multiplicity result was obtained under certain restrictions on the dimension and the fractional parameter. 

Motivated by the above developments and the limited understanding of Kirchhoff-type problems in the mixed local--nonlocal setting, we aim to further investigate this class of problems and extend the existing results in several directions. We now present the main results of this work, whose proofs are deferred to the subsequent sections. We begin with the study of problem \eqref{p} in the sublinear case \( q \in (1,p) \). In addition to the intrinsic difficulties arising from the mixed local--nonlocal operator, the analysis is further complicated by the lack of compactness associated with the critical nonlinearity. Moreover, the presence of the Kirchhoff term introduces additional nonlocal features, making the problem significantly more delicate. These difficulties are overcome through a careful analysis of the associated Palais Smale sequences. Using topological arguments based on Krasnoselskii genus theory, we establish the following result.
\begin{theorem}\label{inftysoln}
    Let \eqref{m} hold true and let $1<q<p$. Then, there exists $\lambda^*>0$ such that, for any $\lambda \in (0,\lambda^*)$, problem \eqref{p} admits infinitely many nontrivial solutions. 
\end{theorem}
\begin{rem}\label{gsneg}
In the semilinear case, the direct method of the calculus of variations yields the existence of a nonnegative, nontrivial ground state solution. More precisely, if dimension $N\geq 4$, exponents $p=2$ and $q\in(1,2)$, then there exists $\lambda_0>0$ such that problem \eqref{p} admits a ground state solution $u_*$ satisfying $I_\lambda(u_*)<0,$
for any $\lambda\in(0,\lambda_0)$ where $I_\lambda$ is the energy functional corresponding to \eqref{p} as defined in \eqref{eq:energy}. For further details, we refer the reader to the end of Section \ref{sec:sublinear}.  
\end{rem}

Theorem \ref{inftysoln} extends \cite[Theorem 1.1]{jdemixed} to the Kirchhoff setting. 
We next consider the case \(q=p\theta\) in order to study problem \eqref{p} within a homogeneous framework. To this end, we specify the Kirchhoff function \(M\) so as to recover a suitable notion of linearity. More precisely, in order to preserve both homogeneity and the nonlocal nature of the operator, we consider \eqref{md}. 
However, this choice renders the problem degenerate, thereby intensifying the lack of compactness and requiring a more refined analysis of the associated Palais Smale sequences. In order to overcome this issue, we employ the classical cohomological index theory, see \cite{PAO10}, to get a multiplicity result. For this, we first recall the Kirchhoff eigenvalue problem related to \eqref{md}
\begin{equation}
\label{eigen}
\left\{
\begin{aligned}
 \|\nabla u\|_{p}^{(\theta-1)p} \big(- \Delta_p u + (-\Delta_p)^s u \big) &= \lambda |u|^{p\theta-2}u \quad &&\text{in } \Omega, \\
u &= 0 \quad &&\text{in } \mathbb{R}^N \setminus \Omega.
\end{aligned}
\right.
\end{equation}
Then, we denote with $\{\lambda_k\}_{k}$ the sequence of eigenvalues nontrivially solving \eqref{eigen} when $\lambda=\lambda_k$.
Furthermore, we set the optimal Sobolev constant as given by
 \begin{equation}\label{bsc}
     S:= \inf_{\substack{v \in W_0^{1,p}(\Omega) \\ v \not\equiv 0}} 
\frac{\|\nabla v\|_{p}^p}{\|v\|_{p^*}^p}.
 \end{equation}
Thus, our next multiplicity result for \eqref{p} occurs when parameter $\lambda$ falls on a range depending on $\{\lambda_k\}_{k}$ and on $S$. 

\begin{theorem}\label{thm:mullinear}
Let \eqref{md} hold true and let $p < N <q= \theta p < p^*$. Set 
$$\widetilde{\lambda} := S^\theta |\Omega|^{\frac{\theta p - p^*}{p^*}}$$
where $S$ is defined in \eqref{bsc}.
Then, considering $\{\lambda_k\}_{k}$ the eigenvalues of \eqref{eigen}, the following assertions hold:
\begin{enumerate}
\item[(i)] If $\lambda_1 - \widetilde{\lambda} < \lambda < \lambda_1$, then problem \eqref{p} admits a pair of nontrivial solutions $\pm u_\lambda$ such that $u_\lambda \to 0$ as $\lambda \nearrow \lambda_1.$
\item[(ii)] If $\lambda_k \le \lambda < \lambda_{k+1} = \cdots = \lambda_{k+m} < \lambda_{k+m+1}$
for some $k, m \in \mathbb{N}$, and $\lambda > \lambda_{k+1} - \widetilde{\lambda}$, then problem \eqref{p} admits $m$ distinct pairs of nontrivial solutions $\pm u_{j,\lambda}$, $j=1,\dots,m$, such that $u_{j,\lambda} \to 0$  as $\lambda \nearrow \lambda_{k+1}.$
\end{enumerate}
\end{theorem}
Theorem \ref{thm:mullinear} generalizes \cite[Theorem 1.2]{WXZ18} to the setting of mixed local--nonlocal operators. Now,
we consider the case $q\in(p,p^*)$ and as in \cite{jdemixed} we introduce the parameters
\begin{equation}
\label{eq:params}
m_{N,p,s} := \min\left\{\frac{N-p}{p-1},\, p(1-s)\right\}, 
\qquad 
\beta_{N,p,q} := N - \frac{q(N-p)}{p}.
\end{equation}
The joint conditions $p<q<p^*$ and $m_{N,p,s} > \beta_{N,p,q}$ imply that
\[
q > \max\left\{p,\, p^* - \frac{p}{p-1}\right\},
\]
which coincides with the range considered in \cite{peral}, where multiplicity results are established for the $p$-Laplacian critical problems with superlinear subcritical perturbations. On the other hand, in the local case $s=1$, one has $m_{N,p,1} \leq \beta_{N,p,q}$ for any admissible parameters. Unlike the case \cite[Theorem 1.3]{jdemixed}, in the superlinear regime $q\in (p,p^*)$, the presence of the Kirchhoff term in \eqref{p} significantly affects the variational structure of the associated energy functional. Indeed, in \cite[Theorem 1.3]{jdemixed} the authors provide a dichotomy for the existence of a mountain pass solution under different values for parameters $\lambda$, $m_{N,p,s}$ and $\beta_{N,p,q}$. While, for \eqref{p} when $q\in (p,p^*)$, we get five different cases which prove the existence of a solution of \eqref{p}, which is not always of mountain pass type. This novelty is mainly due to the compactness property of the energy functional $I_\lambda$, associated to \eqref{p}. Indeed, in the superlinear case $I_\lambda$ satisfies the Palais Smale condition $(PS)_c$ whenever $c<c_\lambda$, with
{\[c_\lambda:=\
\left(\frac{1}{p}-\frac{1}{p^*}\right)(aS)^{N/p}-\lambda^{\frac{p\theta}{p\theta-q}}\left(\frac{p\theta-q}{p^*pq\theta}\right)\frac{\left((p^*-p)|\Omega|^\frac{p^*-q}{p^*}S^{-q/p}\right)^\frac{p\theta}{p\theta-q}}{\left(b(p^*-p\theta)\right)^\frac{q}{p\theta-q}}.\]}
We can easily see that $c_\lambda\to-\infty$ as $\lambda\to\infty$ and this is one of the reason why sometimes we have difficulty to construct a mountain pass solution $u$ with positive energy $I_\lambda(u)>0$. For a detailed explanation, we refer to Remark \ref{osservazione}.
In any case, we analyze the behavior of the Talenti functions associated with the $p$-Laplacian and we use the resulting estimates to investigate the mountain pass geometry, thereby yielding the existence of solution for \eqref{p}.

    \begin{theorem}\label{T1}
		Let	\eqref{m} hold true. Then, considering $m_{N,p,s}$ and $\beta_{N,p,q}$ in \eqref{eq:params}, the following statements hold:
		\begin{enumerate}
			\item [(i)] If $1<p<q<p\theta<p^*$, $m_{N,p,s}>\beta_{N,p,q}$ and $p\theta<q\frac{m_{N,p,s}}{\beta_{N,p,q}}$, then there exists $\Lambda>0$ such that for any  { $\lambda\in (0,\Lambda)$} problem \eqref{p} admits at least one nontrivial  solution of mountain pass type, for small value of $b$ in \eqref{m}.
            \item[(ii)] If $1<p<q<p\theta<p^*$, $m_{N,p,s}>\beta_{N,p,q}$ and $p\theta\geq q\frac{m_{N,p,s}}{\beta_{N,p,q}}$, then for any $\lambda>0$ problem \eqref{p} admits at least one nontrivial  solution, for small value of $b$ in \eqref{m}.
			\item [(iii)] If ${1<p<p\theta\leq q<p^*}$ and  ${m_{N,p,s}}> \beta_{N,p,q}$, then for any $\lambda>0$ problem \eqref{p} admits at least one nontrivial  solution, for small value of $b$ in \eqref{m}.
	\item [(iv)] If ${1<p<q< p\theta<p^*}$ and  ${m_{N,p,s}}\leq \beta_{N,p,q}$, then there exists $\lambda_*>0$ such that for any $\lambda\geq\lambda_*$ problem \eqref{p} admits at least one nontrivial  solution.
				\item [(v)] If ${1<p<p\theta\leq q<p^*}$  and  ${m_{N,p,s}}\leq \beta_{N,p,q}$, then there exists $\lambda_{**}>0$ such that for any $\lambda\geq\lambda_{**}$ problem \eqref{p} admits at least one nontrivial  solution $u_\lambda$ of mountain pass type. Moreover, $\|u_\lambda\|\to 0$ when $\lambda\to\infty$.
		\end{enumerate}  
	\end{theorem}
The symbol $\|\cdot\|$ in Theorem \ref{T1} denotes the norm of the solution space $X_0(\Omega)$, which will be introduced in Section \ref{prlm}. We point out that with Theorems \ref{inftysoln} and \ref{T1} we study \eqref{p} when $q\in(1,p)$ and $q\in(p,p^*)$. The linear case $q=p$ is fairly delicate, even when $M(\cdot)\equiv1$, because of the mixed nature of main operator. Indeed, in \cite{DeGiov, Peral87} the authors solve the $p$-Laplacian critical problem with linear perturbation whenever dimension $N\geq p^2$. We observe that when $q=p$, parameter $\beta_{N,p,p}=p$ and assumption $N\geq p^2$ guarantees that $(N-p)/(p-1)\geq p$, which is strongly used in \cite{DeGiov, Peral87}. In our case, we would have $m_{N,p,s}$ in place of $(N-p)/(p-1)$, but since $s\in(0,1)$ we always get  $m_{N,p,s}<p=\beta_{N,p,p}$. For this reason, the same approach of \cite{DeGiov, Peral87} can not work in the study of \eqref{p} with $q=p$. We plan to cover this linear case in a forthcoming paper.
	
Instead, we investigate the multiplicity results for \eqref{p} in the superlinear case $q\in(p,p^*)$. for this, we observe that the perturbation nonlinearity $|u|^{q-2}u$ is odd, and consequently the energy functional $I_\lambda$ is even. This symmetry suggests the existence of multiple critical points. To this end, we apply a variant of the Symmetric Mountain Pass Theorem to obtain multiplicity results for sufficiently large values of the parameter $\lambda$.
\begin{theorem}\label{MR} 
Let \eqref{m} hold true and let $p<q<p^*$. Then,  for any given $k\in \mathbb{N}$, there exists $\lambda_k^*>0$ such that problem \eqref{p} admits  at least $k$ pairs of nontrivial solutions for any $\lambda\geq \lambda_k^*$.
\end{theorem}
Theorem \ref{MR} generalizes and extends \cite[Theorem 1.1]{ZAMP} to the framework of mixed local--nonlocal operators. Moreover, a careful inspection of the proof reveals that the assumption $b>0$ is not essential in \eqref{m}. Indeed, the same arguments remain valid for $b=0$, and hence Theorem \ref{MR} continues to hold in this case. In particular, this provides a new multiplicity result even for the prototype problem corresponding to $M(t)\equiv 1$.

Our next result establishes the existence of a global minimizer for energy functional $I_\lambda$ associated to \eqref{p}, by combining variational arguments with a careful analysis of the fiber maps. For this, we assume $M:\mathbb R_0^+\to\mathbb R_0^+$ is continuous satisfying
\begin{equation}\label{s1}\tag{$m_1$}
    \begin{aligned}
        \inf_{t>0}\frac{M(t)}{t^{\frac{p^*}{p}-1}}>S^{-\frac{p^*}{p}},
    \end{aligned}
\end{equation}
\begin{equation}\label{s11}\tag{$m_2$}
    \begin{aligned}
\lim_{t \to 0^+}\frac{\widehat{M}(t)}{t} > 0, 
    \end{aligned}
\end{equation}
\begin{equation}\label{s12}\tag{$m_3$}
    \begin{aligned}
\lim_{t \to\infty}   \frac{\widehat{M}(t)}{t^{\frac{r}{p}}} > 0 
 \text{ for some } r>p^*, 
    \end{aligned}
\end{equation}
\begin{equation}\label{s14}\tag{$m_4$}
    \begin{aligned}
\widehat{M}(t+s) \geq \widehat{M}(t) + \widehat{M}(s), \text{ for any } t, s>0,
    \end{aligned}
\end{equation}
\begin{equation}\label{s15}\tag{$m_5$}
    \begin{aligned}
\widehat{M}(t+s) \leq \widehat{M}(t) + \widehat{M}(s) 
+ C(\theta)\big(t^{\theta-1}s + s^{\theta-1}t\big),
\text{ for any } t, s>0,
    \end{aligned}
\end{equation}
where $\widehat{M}(t)=\int_0^{t}M(s)ds$ and $S$ is the best Sobolev constant given in \eqref{bsc}. Clearly, the model in \eqref{p} satisfies \eqref{s1}-\eqref{s15}. Furthermore, when $M(\cdot)$ is of the form \eqref{m}, condition \eqref{s1} necessarily implies \(p^*<p\theta\) and \eqref{s1} is equivalent to
$$
a^{\Theta-1}b>
\frac{1}{\Theta-1}
\left(S^{-\frac{p^*}{p}}\left(1-\frac{1}{\Theta}\right)\right)^\Theta,
\text{ for }
\Theta:=\frac{(N-p)(\theta-1)}{p}.
$$
In particular, for \(p=2,\) and  \(\theta=2\) ,  \eqref{s1} holds if and only if
$$
a^{\frac{N-4}{2}} b > \frac{2 (N-4)^{\frac{N-4}{2}}}{S^{\frac{N}{2}} (N-2)^{\frac{N-2}{2}}}, \text{ and } N\geq 4.
$$
which matches the assumption in \cite[Theorem 1.5]{FaraciSilva} for the local settings.
\begin{theorem}\label{thm:globalminimizer}
Let \eqref{s1}-\eqref{s15} hold true and let $p<q<p^*$ and ${m_{N,p,s}}>\beta_{N,p,q}$, with $m_{N,p,s}$ and $\beta_{N,p,q}$ given in \eqref{eq:params}. Then, there exists \( \lambda_0^* \geq 0 \) such that the following statements hold:
\begin{enumerate}
\item[(i)] If \( \lambda > \lambda_0^* \), then the energy functional \( I_\lambda \) admits a global minimizer \( u_\lambda \) such that $I_\lambda(u_\lambda) < 0$. Moreover,  \( u_\lambda \neq 0 \).
\item[(ii)] If \( \lambda = \lambda_0^* \), then the functional \( I_\lambda \) admits a global minimizer \( u_{\lambda_0^*} \) such that $I_{\lambda_0^*}(u_{\lambda_0^*}) = 0$. Moreover,  \( u_{\lambda_0^*} \neq 0 \).
\item[(iii)] If \( \lambda < \lambda_0^* \), then for any \( u \in X_0(\Omega) \setminus \{0\} \) we have $I_\lambda(u) > 0$. Therefore, \( u_\lambda = 0 \) is the unique global minimizer of \( I_\lambda \).
\end{enumerate}
\end{theorem}
We recall $I_\lambda$ is the energy functional defined in the solution space $X_0(\Omega)$, which will be introduced in Section \ref{prlm}.
The final result of this manuscript highlights the necessity of the parameterized perturbation.
\begin{theorem}\label{thm:nonexistence}
Let \eqref{s1} hold true and let $p<q<p^*$ and ${m_{N,p,s}}>\beta_{N,p,q}$, with $m_{N,p,s}$ and $\beta_{N,p,q}$ given in \eqref{eq:params}.  Then there exists a constant \( \lambda_1^* > 0 \) such that, for any \( \lambda \in (-\infty, \lambda_1^*) \), problem \eqref{p} admits only the trivial solution.
\end{theorem}
We point out that Theorem \ref{thm:nonexistence} and Theorem \ref{T1} are not contradictory. Indeed, the assumption \eqref{s1} in Theorem \ref{thm:nonexistence} necessarily implies \(p^*<p\theta\), whereas  the condition $p\theta<p^*$ is assumed in Theorem \ref{thm:globalminimizer}.

We  emphasize that the results presented in Theorems \ref{inftysoln}--\ref{thm:nonexistence} are new even in the case \(p=2\). The paper is organized as follows. In Section \ref{prlm}, we introduce the basic notations and some technical lemmas. In Section \ref{sec:compact}, we analyze the compactness properties of the energy functional $I_\lambda$. In Section \ref{sec:sublinear}, we prove Theorem \ref{inftysoln} and Remark \ref{gsneg}. In Section \ref{sec:degenerate}, we cover the linear degenerate case of Theorem \ref{thm:mullinear}. In Sections \ref{sec:superlinear1} and \ref{sec:superlinear2}, we prove the superlinear cases of Theorems \ref{T1} and \ref{MR}, respectively. Finally, in Section \ref{sec:superlinear3} we prove both Theorem \ref{thm:globalminimizer} and Theorem \ref{thm:nonexistence}.

\section{Preliminaries }\label{prlm}
For an open, bounded set $\Omega \subset \mathbb{R}^N$ and $t\in[1,\infty)$, the Lebesgue space $L^t(\Omega)$ consists of all measurable functions $u:\Omega \to \mathbb{R}$ such that
\[
\|u\|_{t}:= \left( \int_\Omega |u|^t \, dx \right)^{1/t} < \infty.
\]
The Sobolev space $W^{1,t}(\Omega)$ is defined by 
$$W^{1,t}(\Omega) := \{u \in L^t(\Omega) : \nabla u \in L^t(\Omega)\},$$
endowed with the norm 
$$\|u\|_{W^{1,t}(\Omega)} := \|u\|_{t} + \|\nabla u\|_{t}.$$
We denote by $W^{1,t}_0(\Omega)$ the closure of $C_c^\infty(\Omega)$ in $W^{1,t}(\Omega)$. We recall the embedding $W_0^{1,t}(\Omega) \hookrightarrow L^r(\Omega)$ is continuous for $r\in[1,t^*)$ and compact for $r\in[1,t^*)$, with the optimal Sobolev embedding constant given in \eqref{bsc} when $t=p$.

For $s\in(0,1)$ and $t\in(1,\infty)$, the fractional Sobolev space $W^{s,t}(\mathbb{R}^N)$ is defined as 
$$W^{s,t}(\mathbb{R}^N) := \left\{ u \in L^t(\mathbb{R}^N) : [u]_{s,t} < \infty \right\},$$
where the Gagliardo seminorm is given by
\[
[u]_{s,t} := \left( \iint_{\mathbb{R}^{2N}} \frac{|u(x)-u(y)|^t}{|x-y|^{N+st}} \, dx\,dy \right)^{1/t}.
\]
This space $W^{s,t}(\mathbb{R}^N)$ is a Banach space with norm
\[
\|u\|_{W^{s,t}(\mathbb{R}^N)} := \left( \|u\|_{t}^t + [u]_{s,t}^t \right)^{1/t}.
\]
For further details, we refer to \cite{DPV12}. In order to incorporate Dirichlet boundary conditions for the homogeneous type mixed local-nonlocal operator, we define
\begin{equation*}
    X_0(\Omega):=\left\{u\in W^{1,p}(\mathbb{R}^N):u|_{\Omega}\in W^{1,p}(\Omega) \ \textrm{and} \  u=0 \ \textrm{a.e. \ in}  \ \mathbb{R}^N\setminus\Omega\right\},
\end{equation*}
 which is a separable and uniformly convex Banach space endowed with the norm 
 \begin{equation*}
     \|u\|:=\left(\|\nabla u\|^p_p+[u]^p_{s,p}\right)^\frac{1}{p}.
 \end{equation*}
 We recall that there exists a constant $C = C(N,p,s,\Omega) > 0$ such that $[u]_{s,p} \leq C \|u\|$ for any $u \in X_0(\Omega),$ see \cite[Lemma 2.1]{BSM22}. 

Problem \eqref{p} admits a variational formulation. The associated energy functional $I_\lambda:X_0(\Omega) \to \mathbb{R}$ is defined by
\begin{equation}\label{eq:ilambda}
    \begin{aligned}
        I_\lambda(u)=\frac{1}{p}\widehat{M}(\|u\|^p)- \frac{\lambda}{q}\|u\|_q^q-\frac{1}{p^*}\|u\|_{p^*}^{p^*}
    \end{aligned}
\end{equation}
where $\widehat{M}(t)=\int_{0}^{t}M(s)\,ds$. In the particular case $M(\cdot)$ has the form \eqref{m}, the functional $I_\lambda$ can be written as
\begin{equation}
    \label{eq:energy}
    I_\lambda(u)=\frac{a}{p}\|u\|^p+\frac{b}{p\theta}\|u\|^{p\theta}
-\frac{\lambda}{q}\|u\|_q^q-\frac{1}{p^*}\|u\|^{p^*}_{p^*}.
\end{equation}
Critical points of $I_\lambda$ correspond to weak solutions of \eqref{p}. More precisely, we say that $u\in X_0(\Omega)$ is a weak solution of \eqref{p} if for any $v\in X_0(\Omega)$ we have
 \begin{equation}\label{soln}
M(\|u\|^p)\big(\mathfrak{A}_p(u,v)+\mathcal{A}_{p}(u,v,\mathbb{R}^{2N})\big)=\lambda\int_{\Omega}|u|^{q-2}uv\,dx+\int_{\Omega}|u|^{p^*-2}uv\,dx,
\end{equation}
where we denote
\begin{equation*}
    \begin{aligned}
    \mathfrak{A}_{p}(u,v) &= \int_{\Omega} |\nabla u|^{p-2}\nabla u \cdot \nabla v \,dx, \\
    \mathcal{A}_{p}(u,v,\mathbb R^{2N}) &= \iint_{\mathbb R^{2N}} \frac{|u(x)-u(y)|^{p-2}(u(x)-u(y))(v(x)-v(y))}{|x-y|^{N+ps}} \, dx \, dy.
    \end{aligned}
\end{equation*} 
Next, we recall some standard estimates for the Talenti functions associated with $-\Delta_p$. They will play a crucial role in the study of \eqref{p} in the superlinear case $q\in(p,p^*)$, along Sections \ref{sec:superlinear1} and \ref{sec:superlinear3}.
\begin{theorem}\label{thm:talenti-estimates} (see \cite[Lemmas 5.1--5.3]{jdemixed})
Let $0 \in \Omega$, and let $r>0$ be such that $B_{2r}(0)\subset \Omega$. Consider
\[
U_\varepsilon(x) := K_{N,p}\,
\frac{\varepsilon^{\frac{N-p}{p(p-1)}}}
{\left(\varepsilon^{\frac{p}{p-1}} + |x|^{\frac{p}{p-1}}\right)^{\frac{N-p}{p}}},
\qquad \varepsilon > 0,
\]
where $K_{N,p} := \left[ N\left(\frac{N-p}{p-1}\right)^{p-1} \right]^{\frac{N-p}{p^2}}.$
Let $\phi_r \in C_c^\infty(\Omega)$ satisfy $\phi_r \equiv 1$ in $B_r(0)$ and $\phi_r \equiv 0$ in $\mathbb{R}^N \setminus B_{2r}(0)$, and set
\begin{equation}\label{eq:ue}
u_\varepsilon := \phi_r U_\varepsilon \quad v_\varepsilon :=\frac{u_\varepsilon}{\|u_\varepsilon\|_{{p^*}}}.
\end{equation}
Then, considering $S$ in \eqref{bsc}, the following estimates hold:
\begin{equation}\label{eq:est}
\left\{
\begin{aligned}
&\|\nabla v_\varepsilon\|_{p}^p \leq S + O\big(\varepsilon^{\frac{N-p}{p-1}}\big), && \text{as } \varepsilon \to 0^+,\\
&\|v_\varepsilon\|_{q}^q \geq C\,\varepsilon^{\,N-\frac{q(N-p)}{p}}, && \text{if } q>p^*\left(1-\frac{1}{p}\right),\\
&[v_\varepsilon]_{s,p}^p = O\big(\varepsilon^{m_{N,p,s}}\big), && \text{as } \varepsilon \to 0^+.
\end{aligned}
\right.
\end{equation}
\end{theorem}

We also recall a version of the concentration-compactness principle for mixed local-nonlocal operators, which we will use in Sections \ref{sec:compact} and \ref{sec:superlinear3}. For this purpose, we first introduce the relevant framework. The fractional gradient of a function \( u \) is defined by
\[
|D^s u|^p(x) := \int_{\mathbb{R}^N} \frac{|u(x+h) - u(x)|^p}{|h|^{N+sp}}\,dh.
\]
For \( u \in X_0(\Omega) \), we have $[u]_{s,p}^p = \int_{\mathbb{R}^N} |D^s u(x)|^p\,dx.$
\begin{lem}\label{lem:concmp}(see \cite[Proposition 4.1]{BCD25})
Let $\{u_n\}_n \subset X_0(\Omega)$ be a bounded sequence. Then, up to a subsequence, still denoted by $\{u_n\}_n$, there exists $u_0 \in X_0(\Omega)$ such that $u_n \rightharpoonup u_0 \text{ in } X_0(\Omega).$
Define the measures
\[
\mu_n := \big(|\nabla u_n|^p + |D^s u_n|^p\big)\,dx,
\qquad
\nu_n := |u_n|^{p^*}\,dx.
\]
Then $\{\mu_n\}$ and $\{\nu_n\}$ are bounded and tight sequences of measures. Consequently, there exist two nonnegative Radon measures $\mu_0$ and $\nu_0$ such that $\mu_n \overset{*}{\rightharpoonup} \mu_0,$ 
$\nu_n \overset{*}{\rightharpoonup} \nu_0
\text{ in } \mathcal{M}(\mathbb{R}^N),$ which is the set of all finite Radon measures.
Moreover, there exist at most countable index set $J$, points $\{x_j\}_{j \in J} \subset \mathbb{R}^N$, and positive numbers $\{\mu_j\}_{j \in J}$, $\{\nu_j\}_{j \in J}$ such that
\[
\mu_0 \ge \big(|\nabla u_0|^p + |D^s u_0|^p\big)\,dx + \sum_{j \in J} \mu_j \delta_{x_j},
\qquad \mu_j = \mu_0(\{x_j\}),
\]
\[
\nu_0 = |u_0|^{p^*}\,dx + \sum_{j \in J} \nu_j \delta_{x_j},
\qquad \nu_j = \nu_0(\{x_j\}),
\]
and
\begin{equation}
S\, \nu_j^{\frac{p}{p^*}} \le \mu_j \quad \text{for any } j \in J.
\label{eq:cc}
\end{equation}
\end{lem}

We conclude this section fixing some notations.
Throughout this paper, the symbols $k$, $M$, $C$, etc., denote generic positive constants whose values may change from line to line. 
For $x_0 \in \mathbb{R}^N$ and $R>0$, we denote by $B_R(x_0)$ the open ball of radius $R$ centered at $x_0$, and simply write $B_R$ when the center is irrelevant.
Throughout the manuscript, we assume $1<p<N$ and $0<s<1$, without further mentioning. The quantities $S$, $m_{N,p,s}$ amd $\beta_{N,p,q}$ are as defined in the Introduction. We write \(f(x)=o(g(x))\) as \(x\to0\) if $\frac{f(x)}{g(x)}\to0,$
and \(f(x)=O(g(x))\) as \(x\to0\) if $\frac{f(x)}{g(x)}$
remains bounded as \(x\to0\).
\section{Compactness Results}\label{sec:compact}
We start this section by recalling the definition of a Palais Smale sequence at level $c$, namely, a $(PS)_c$ sequence for the energy functional $I_\lambda$ and proving the boundedness of such sequences in our case.
\begin{definition}
    We say $I_\lambda$ satisfy $(PS)_c$ condition if for any sequence $\{u_n\}_n\subset X_0(\Omega)$ such that
	\begin{equation}
		\label{psc}
		I_\lambda(u_n)\to c \ \mathrm{in} \ \mathbb{R}, \ \mathrm{and} \ I_{\lambda}^{'}(u_n)\to 0, \ \mathrm{in} \ (X_0(\Omega))^*,
	\end{equation} 
	admits a convergent subsequence.
\end{definition}
\begin{lem}\label{bdd}
		Let \eqref{m} hold true, $1<q<p^*$ and let $\lambda>0$. Let $\{u_n\}_n\subset X_0(\Omega)$ satisfy \eqref{psc}. Then $\{u_n\}_n$ is bounded in $ X_0(\Omega)$.	\end{lem}
	\begin{proof} Let $\{u_n\}_n\subset X_0(\Omega)$ satisfy \eqref{psc}. {We split the proof into the following case with different range of the choice of $q$.}
		
\vspace{0.1cm}
	  \textbf{Case $(i)$.} If {$1<\min\{p,q\}\leq\max\{p,q\}<p\theta<p^*$}, then using Hölder’s inequality and \eqref{bsc}, we have
			\begin{align}\label{asym}
				I_\lambda(u_n)-\frac{1}{p^*}I'_\lambda(u_n)u_n&=a\left(\frac{1}{p}-\frac{1}{p^*}\right)\|u_n\|^p+b\left(\frac{1}{p\theta}-\frac{1}{p^*}\right)\|u_n\|^{p\theta}-\lambda\left(\frac{1}{q}-\frac{1}{p^*}\right)\|u\|_{q}^{q}\nonumber\\
				&\geq a\left(\frac{1}{p}-\frac{1}{p^*}\right)\|u_n\|^p+b\left(\frac{1}{p\theta}-\frac{1}{p^*}\right)\|u_n\|^{p\theta}\nonumber\\
				&\quad-\lambda \left(\frac{1}{q}-\frac{1}{p^*}\right)|\Omega|^\frac{p^*-q}{p^*}S^{-q/p}\|u_n\|^q\nonumber\\
				&\geq b\left(\frac{1}{p\theta}-\frac{1}{p^*}\right)\|u_n\|^{p\theta}-\lambda \left(\frac{1}{q}-\frac{1}{p\theta}\right)|\Omega|^\frac{p^*-q}{p^*}S^{-q/p}\|u_n\|^q\nonumber
			\end{align} which gives the desired result.
		
			\vspace{0.1cm}
	  \textbf{Case $(ii)$.} If {$1<p<p\theta\leq q<p^*$}, then we have
			\begin{align*}
				I_\lambda(u_n)-\frac{1}{q}I'_\lambda(u_n)u_n&=a\left(\frac{1}{p}-\frac{1}{q}\right)\|u_n\|^p+b\left(\frac{1}{p\theta}-\frac{1}{q}\right)\|u_n\|^{p\theta}-\left(\frac{1}{p^*}-\frac{1}{q}\right)\|u\|_{p^*}^{p^*}\\
				&\geq a \left(\frac{1}{p}-\frac{1}{q}\right)\|u_n\|^p-\left(\frac{1}{p^*}-\frac{1}{q}\right)\|u\|_{p^*}^{p^*},\nonumber\\
				&\geq a \left(\frac{1}{p}-\frac{1}{q}\right)\|u_n\|^p\nonumber.
			\end{align*} As $\{u_n\}_n$ satisfies \eqref{psc}, we can conclude that $\{u_n\}_n$ is bounded in $X_0(\Omega)$.
	\end{proof} 
Next, we show that the convergence (compactness) can be recovered below certain levels.
\begin{lem}\label{sublinearcompactness}
    Let \eqref{m} hold true, let $\lambda>0$ and $S$ be the best constant defined in \eqref{bsc}. We have the following two possibilities
						\begin{enumerate}\itemsep=2pt
			\item[(i)] if $1<\min\{p,q\}\leq\max\{p,q\}<p\theta<p^*$, then the functional $I_\lambda$ satisfies the $(PS)_c$ condition for any $c<c_\lambda$, where 
	{\[c_\lambda:=\left(\frac{1}{p}-\frac{1}{p^*}\right)(aS)^{N/p}-\lambda^{\frac{p\theta}{p\theta-q}}\left(\frac{p\theta-q}{p^*pq\theta}\right)\frac{\left((p^*-p)|\Omega|^\frac{p^*-q}{p^*}S^{-q/p}\right)^\frac{p\theta}{p\theta-q}}{\left(b(p^*-p\theta)\right)^\frac{q}{p\theta-q}};\]}
	\item[(ii)] if $1<p<p\theta\leq q<p^*$, then the functional $I_\lambda$ satisfies the $(PS)_c$ condition for any $c<\overline{c}$, where
			$$\overline{c}:=\left(\frac{1}{p\theta}-\frac{1}{p^*}\right)(S a)^{N/p}.$$
							\end{enumerate}
\end{lem}		
\begin{proof}
    Consider the sequence as in Lemma \ref{bdd}, so there exists $u_0\in X_0(\Omega)$ such that up to a subsequence, we have
		\begin{align}\label{convg}
			&u_n \rightharpoonup u_0, \  \textrm{in} \ X_0(\Omega), \|u_n\|\to \mu, \ u_n(x)\to u_0(x), \ a.e. \ \textrm{in} \ \mathbb{R}^N,\nonumber\\
			&  \ u_n \to u_0\ \textrm{in} \ L^r(\Omega), \ \|u_n-u_0\|_{p^*}\to l,  \ \textrm{for} \ \textrm{some} \ l\geq 0,
		\end{align} as $n\to \infty$ for $r\in [1,p^*)$. Thus from \eqref{convg},  \cite[Lemma 2.2]{jdemixed} and the Brézis Lieb Lemma, we have the following
			\begin{equation}\label{libe}
			\left\{
			\begin{aligned}
			&\|\nabla u_n-\nabla u\|^p_p=\|\nabla u_n\|^p_p-\|\nabla u_0\|^p_p+o_n(1),\\
			&[ u_n- u_0]^p_{s,p}=[u_n]^p_{s,p}-[u_0]^p_{s,p}+o_n(1),\\
			& \|u_n-u_0\|^{p^*}_{p^*}=\|u_n\|^{p^*}_{p^*}-\|u_0\|^{p^*}_{p^*}+o_n(1).
			\end{aligned}
		\right.
	\end{equation} Moreover, as $\{u_n\}_n$ is bounded, upto a subsequence we could have 
		\begin{align}\label{dint}
        \mathcal{A}_{p}(u_n,v,\mathbb{R}^{2N}) \to  \mathcal{A}_{p}(u_0,v,\mathbb{R}^{2N})
		\end{align} 
		for any $v\in X_0(\Omega)$. Our claim is $\|u_n-u_0\|= o_n(1)$.   From \eqref{psc}, we get 
        \begin{equation}\label{limit}
            \begin{aligned}
              o_n(1)=(a+b\|u_n\|^{p(\theta-1)})&(\mathfrak{A}_p(u_n,v)+\mathcal{A}_{p}(u_n,v,\mathbb{R}^{2N})) 
              \\
              &-\lambda\int_{\Omega}|u_n|^{q-2}u_nvdx
              -\int_{\Omega}|u_n|^{p^*-2}u_nv dx. 
            \end{aligned}
        \end{equation}
        Testing \eqref{limit} with $(u_n-u_0)$, and 
        using estimates in \eqref{convg} and \eqref{dint}, we have
		\begin{align*}
			o_n(1)&=(a+b\mu^{p\theta-p})\left(\|\nabla u_n\|^p-\|\nabla u_0\|^p+[u_n]^p_s-[u_0]^p_s\right)-\|u_n\|_{p^*}^{p^*}+ \|u_0\|_{p^*}^{p^*}.
		\end{align*} Then,  using \eqref{libe}, we have
			\begin{align*}
			o_n(1)&=(a+b\mu^{p\theta-p})(\|\nabla u_n-\nabla u_0\|^p_p+[u_n-u_0]^p_{s,p})-\|u_n-u_0\|_{p^*}^{p^*}\\
			&=(a+b\mu^{p\theta-p})({\|u_n-u_0\|^p})-\|u_n-u_0\|_{p^*}^{p^*},
		\end{align*}
		which implies
		\[(a+b\mu^{p\theta-p})(\lim_{n\to\infty}\|u_n-u_0\|^p)=\lim_{n\to\infty}\|u_n-u_0\|_{p^*}^{p^*}=l^{p^*}.\] If $l=0$, we have nothing to prove. Suppose $l>0$, then using \eqref{bsc}, that is,
		\begin{equation}\label{neq}
l^{p^*-p}\geq S\left(a+b\mu^{p\theta-p}\right).
		\end{equation}
	From here, we obtained that 
		\begin{equation}\label{ebsc}
		{	l^{p^*}\geq (S(a+b\mu^{p\theta-p} ))^\frac{p^*}{p^*-p}\geq (aS)^\frac{p^*}{p^*-p}=(aS)^{N/p}}.
		\end{equation} Moreover,  we could have
            \begin{equation*}
            \begin{aligned}
                (l^{p^*})^\frac{p^*-p}{p}&=(a+b\mu^{p\theta-p})^\frac{p^*-p}{p}(\mu^p-\|u_0\|^p)^\frac{p^*-p}{p}=(a+b\mu^{p\theta-p})^\frac{p^*-p}{p}\left(\lim_{n\to\infty}\|u_n-u_0\|^p\right)^\frac{p^*-p}{p}
                \\
                &\geq (a+b\mu^{p\theta-p})^\frac{p^*-p}{p}(Sl^p)^\frac{p^*-p}{p}\overset{\eqref{neq}}{\geq} (a+b\mu^{p\theta-p})^\frac{p^*-p}{p}  S^\frac{p^*-p}{p} S\left(a+b\mu^{p\theta-p}\right)
                \\
                &=(a+b\mu^{p\theta-p})^\frac{p^*}{p}  S^\frac{p^*}{p}.
            \end{aligned}
        \end{equation*}
        This allow us to conclude $(\mu^p)^\frac{p^*-p}{p}\geq (\mu^p-\|u_0\|^p)^\frac{p^*-p}{p}
			\geq (a+b\mu^{p\theta-p}) S^\frac{p^*}{p},$
        and thus, we have
		\begin{equation}\label{na2}
		{\mu^p\geq a^\frac{p}{p^*-p}S^{N/p}}.  
		\end{equation}
		From this, we distinguish the two cases according to the theorem.
		
    \vspace{0.1cm}
	  \textbf{Case $(i)$.}  Observe that
        \begin{equation*}
            \begin{aligned}
                c+o_n(1)&=I_\lambda(u_n)-\frac{1}{p^*}I'_\lambda(u_n)u_n
                \\
				&=a\left(\frac{1}{p}-\frac{1}{p^*}\right)\|u_n\|^p+b\left(\frac{1}{p\theta}-\frac{1}{p^*}\right)\|u_n\|^{p\theta}-\lambda\left(\frac{1}{q}-\frac{1}{p^*}\right)\|u_n\|^q_q
                \\
                &\geq  a\left(\frac{1}{p}-\frac{1}{p^*}\right)\|u_n\|^p+b\left(\frac{1}{p\theta}-\frac{1}{p^*}\right)\|u_n\|^{p\theta}-\lambda\left(\frac{1}{q}-\frac{1}{p^*}\right)|\Omega|^\frac{p^*-q}{p^*}S^{\frac{-q}{p}}\|u_n\|^q \\			
				&\geq a\left(\frac{1}{p}-\frac{1}{p^*}\right)\|u_n\|^p+b\left(\frac{1}{p\theta}-\frac{1}{p^*}\right)\|u_n\|^{p\theta}-\lambda\left(\frac{1}{q}-\frac{1}{p^*}\right)|\Omega|^\frac{p^*-q}{p^*}S^{\frac{-q}{p}}\|u_n\|^q .
            \end{aligned}
        \end{equation*}
			Next define 
			\[F(t)=b\left(\frac{1}{p\theta}-\frac{1}{p^*}\right)t^{p\theta}-\lambda\left(\frac{1}{q}-\frac{1}{p^*}\right)|\Omega|^\frac{p^*-q}{p^*}S^{\frac{-q}{p}}t^q.\] By finding the critical point of $F(t)$, we have
			\[F(t)\geq -\lambda^{\frac{p\theta}{p\theta-q}}\left(\frac{p\theta-q}{p^*pq\theta}\right)\frac{\left((p^*-q)|\Omega|^\frac{p^*-q}{p^*}S^{-q/p}\right)^\frac{p\theta}{p\theta-q}}{\left(b(p^*-p\theta)\right)^\frac{q}{p\theta-q}}.\]
			Taking $n\to \infty$ and using \eqref{na2}, we get
			\[c\geq a\left(\frac{1}{p}-\frac{1}{p^*}\right) S^{N/p}a^{\frac{p}{p^*-p}} -\lambda^{\frac{p\theta}{p\theta-q}}\left(\frac{p\theta-q}{p^*pq\theta}\right)\frac{\left((p^*-q)|\Omega|^\frac{p^*-q}{p^*}S^{-q/p}\right)^\frac{p\theta}{p\theta-q}}{\left(b(p^*-p\theta)\right)^\frac{q}{p\theta-q}},\]
			which contradicts $c<c_\lambda$. Hence, $l=0$ and by \eqref{libe}, we get the result.
			
			\vspace{0.1cm}
	  \textbf{Case $(ii)$.} It follows from \eqref{convg} and \eqref{libe} that 
			\begin{align*}
				c+o_n(1)&=I_\lambda(u_n)-\frac{1}{p\theta}I'_\lambda(u_n)u_n\\
				&=a\left(\frac{1}{p}-\frac{1}{p\theta}\right)\|u_n\|^p-\lambda\left(\frac{1}{q}-\frac{1}{p\theta}\right)\|u_n\|^q_q+\left(\frac{1}{p\theta}-\frac{1}{p^*}\right)\|u_n\|^{p^*}_{p^*}\\
				&\geq \left(\frac{1}{p\theta}-\frac{1}{p^*}\right)\|u_n\|^{p^*}_{p^*} \geq \left(\frac{1}{p\theta}-\frac{1}{p^*}\right)\left(\|u_n-u_0\|^{p^*}_{p^*}+\|u_0\|^{p^*}_{p^*}\right)\\
				&\geq \left(\frac{1}{p\theta}-\frac{1}{p^*}\right)\left(l^{p^*}+\|u_0\|^{p^*}_{p^*}\right) \overset{\eqref{ebsc}}{\geq} \left(\frac{1}{p\theta}-\frac{1}{p^*}\right) (aS)^{N/p},
			\end{align*} 
            which gives us a contradiction. Thus, $l=0$ and by \eqref{libe}, we can conclude the proof.	
	\end{proof}
    Now, we point out that in Lemma \ref{sublinearcompactness} the threshold $c_\lambda\to-\infty$ as $\lambda\to\infty$. That is, $c_\lambda$ is negative for $\lambda$ large and so the positive mountain pass level can not fall into the range of validity of the Palais Smale condition. For this reason and others, we provide a weaker form for the Palais Smale condition.
	
\begin{lem}\label{weakcompact}
Let \eqref{m} hold true, let $\lambda>0$, $1<q<p^*$ and $S$ be the best constant defined in \eqref{bsc}. Let $\{u_n\}_n\subset X_0(\Omega)$ satisfy \eqref{psc} with  $0<c<\widetilde{c}$, where
$$
\widetilde{c}:=\left(\frac{1}{p}-\frac{1}{p^*}\right)(Sa)^{N/p}.
$$	
Then, there exists $u_0\in X_0(\Omega)$ being a nontrivial critical point for $I_\lambda$ such that, up to a subsequence,  $u_n\rightharpoonup u_0$ in $X_0(\Omega)$ as $n\to \infty$.
\end{lem}	

\begin{proof}
	Let us fix $c\in(0,\widetilde{c})$ and let $\{u_n\}_n$ satisfy \eqref{psc}. By Lemma \ref{bdd}, $\{u_n\}_n$ is bounded in $X_0(\Omega)$ so that there exists $u_0\in X_0(\Omega)$ such that up to a subsequence \eqref{convg} holds true.
	From \eqref{psc} and \eqref{convg} we see that $\langle I'_\lambda(u_0),\varphi\rangle=0$ for any $\varphi\in X_0(\Omega)$, which means  that $u_0$ is a critical point of $I_\lambda$.
	Now, let us prove by contradiction that $u_0$ is nontrivial. If $u_0\equiv0$, by \eqref{psc} we obtain
	\begin{equation}\label{mp1}
		\begin{aligned}
			c+o_n(1)=I_\lambda(u_n) & =\frac{a}{p}\|u_n\|^p+\frac{b}{p\theta}\|u_n\|^{p\theta}
			-\frac{1}{p^*}\|u_n\|_{p^*}^{p^*}+o_n(1)
		\end{aligned}
	\end{equation}
	and
	\begin{equation}\label{mp2}
		\begin{aligned}
			o_n(1)=\langle I'_\lambda(u_n),u_n\rangle & =a\|u_n\|_p^p+b\|u_n\|^{p\theta}
			-\|u_n\|_{p^*}^{p^*}+o_n(1).
		\end{aligned}
	\end{equation}
	Taking \eqref{bsc} into account, it follows
	\begin{align}\label{mp3}
		o_n(1)\geq\|u_n\|^p\left(a-\frac{\|u_n\|^{p^*-p}}{S^{p^*/p}}\right).
	\end{align}
	If $\|u_n\|\to0$, then by \eqref{mp1} we obtain $c=0$, a contradiction.
\\
	Thus, \eqref{mp3} implies that
	\begin{align*}
		\|u_n\|^p\geq a^{\frac{p}{p^*-p}}S^{\frac{p^*}{p^*-p}}+o_n(1),
	\end{align*}
	so that by \eqref{mp1} and \eqref{mp2}, we get
	\begin{align*}
		c & =a\left(\frac{1}{p}-\frac{1}{p^*}\right)\|u_n\|^p+
			b\left(\frac{1}{p\theta}-\frac{1}{p^*}\right)\|u_n\|^{p\theta}+o_n(1) \geq \left(\frac{1}{p}-\frac{1}{p^*}\right)(aS)^{\frac{p^*}{p^*-p}}+o_n(1),
	\end{align*}
	which contradicts $c<\widetilde{c}$.
\end{proof}

\begin{rem}
Since $\theta>1$, we point out that $\overline{c}<\widetilde{c}$, with $\overline{c}$ and $\widetilde{c}$ given respectively in Lemma \ref{sublinearcompactness} and Lemma \ref{weakcompact}. For this reason, the range of validity in Lemma \ref{weakcompact} is bigger.
\end{rem}
Next we study the compactness for $I_\lambda$ in the degenerate case, with $q=p\theta$

\begin{lem}\label{lem:psbdd}
Let \eqref{md} hold true, let $\lambda>0$, $q=p\theta$ and $S$ be the best constant defined in \eqref{bsc}. Then, the functional $I_\lambda$ satisfies the $(PS)_c$ condition for any $c \in(0,c^*)$, where
\[
c^* := \left( \frac{1}{\theta p} - \frac{1}{p^*} \right) S^{\theta\frac{1}{1-\frac{p\theta}{p^*}}}.
\]
\end{lem}
\begin{proof}
Let $\{u_n\}_n$ be a $(PS)_c$ sequence. 
Then
\[
c + o_n(1)\|u_n\| = I_\lambda(u_n) - \frac{1}{\theta p} \langle I_\lambda'(u_n), u_n \rangle 
= \left( \frac{1}{\theta p} - \frac{1}{p^*} \right) \|u_n\|^{p^*}_{p^*} .
\]
First we prove that $\{u_n\}_n$ is bounded in $X_0(\Omega)$. If, by contradiction, $\|u_n\|\to\infty$ then $u_n\|u_n\|^{-1}$ is bounded in $X_0(\Omega)$, thus
\begin{equation}\label{eq:psseq}
    \begin{aligned}
        o_n(1)&=\langle I_\lambda'u_n, u_n\|u_n\|^{-1}\rangle=\frac{1}{\|u_n\|}(\|u_n\|^{p\theta}-\lambda \|u_n\|^{p\theta}_{p\theta}-\|u_n\|_{p^*}^{p^*})
        \\
        &=\frac{1}{\|u_n\|} \left(p\theta I_\lambda(u_n)+\left( \frac{p\theta}{p^*}-1\right)\|u_n\|_{p^*}^{p^*}\right)\to 0 \text{ as } n\to\infty.
    \end{aligned}
\end{equation}
Thus using the assumption of the $(PS)$ sequence we get that $\|u_n\|_{p^*}^{p^*}/\|u_n\|\to 0$ as $n\to \infty.$ Since $\|u_n\|\to\infty$, we have $\|u_n\|_{p^*}^{p^*}/\|u_n\|^{p\theta}=o_n(1).$ Similarly 
$$
\frac{\|u_n\|_{p^*}^{p^*}}{\|u_n\|^{p\theta}}=\frac{\|u_n\|_{p^*}^{p^*}}{\|u_n\|^{p\theta/p^*}}\cdot\frac{1}{\|u_n\|^{p\theta(p^*-1)/p^*}}=o_n(1).
$$
Using Holder inequality, we have 
$$\frac{\|u_n\|_{p\theta}^{p\theta}}{\|u_n\|^{p\theta}}
\leq \frac{\|u_n\|_{p^*}^{p\theta}}{\|u_n\|^{p\theta}}|\Omega|^{1-\frac{p\theta}{p^*}}=o_n(1).$$
Combining the above fact and \eqref{eq:psseq}, we get
$$
o_n(1)=\lim_{n\to\infty}\left(1-\lambda \frac{\|u_n\|_{p\theta}^{p\theta}}{\|u_n\|^{p\theta}}-
\frac{\|u_n\|_{p^*}^{p^*}}{\|u_n\|^{p\theta}}\right),
$$
which is a contradiction. Thus $\{u_n\}_n$ is bounded. 

Now we can apply Proposition \ref{lem:concmp} for $u_n\rightharpoonup u_0$. We claim that $J$ is finite and that for any $i \in J$, either $\nu_i = 0$ or $\nu_i \ge S^{\theta \cdot \frac{1}{1 - \frac{\theta p}{p^*}}},$ where $J,\nu_i,S,\mu_i$ is defined as in Proposition \ref{lem:concmp}.
Let $\psi \in C_0^\infty(\Omega,[0,1])$ be such that $\psi \equiv 1$ on $B_1(0)$, $\psi \equiv 0$ on $B_2^c(0)$, and $\|\nabla \psi\|_\infty \le 2$. For $\varrho > 0$, define $\psi_\varrho(x) := \psi\left( \frac{x - x_i}{\varrho} \right).$
Then $\{\psi_\varrho u_n\}$ is bounded, and since $I_\lambda'(u_n) \to 0$, we have
\begin{equation}
    \begin{aligned}
        \|u_n\|^{p(\theta-1)}(\mathfrak{A}_{p}(u_n,\psi_\varrho u_n)+\mathcal{A}_{p}(u_n,\psi_\varrho u_n,\mathbb{R}^{2N}))=\lambda\int_{\Omega} |u_n|^{p\theta} \psi_\varrho+\int_{\Omega} \psi_\varrho |u_n|^{p^*}
    \end{aligned}
\end{equation}
Thus 
\begin{equation}\label{eq:test}
    \begin{aligned}
       & \|u_n\|^{(\theta-1)p} \left(\int_\Omega |\nabla u_n|^{p-2} \nabla u_n  u_n \nabla \psi_\varrho \,dx +\iint_{\RR^{2N}} \frac{[u_n(x)-u_n(y)]^{p-1}u_n(x)(\psi_\varrho(x)-\psi_\varrho(y))}{|x-y|^{N+sp}}\right)
       \\
& =\|u_n\|^{(\theta-1)p} (\int_\Omega |\nabla u_n|^{p}  \psi_\varrho \,dx +\iint_{\RR^{2N}} \frac{\psi_\varrho(y)|u_n(x)-u_n(y)|^{p}}{|x-y|^{N+sp}}) +\lambda \int_\Omega |u_n|^{\theta p} \psi_\varrho \,dx
\\
&\hspace{9cm}  - \int_\Omega |u_n|^{p^*} \psi_\varrho \,dx + o_n(1). 
    \end{aligned}
\end{equation}
Since $\operatorname{supp}(\psi_\varrho) \subset B_{2\varrho}(x_i)$, by Hölder's inequality and the boundedness of $\{u_n\}_n$ in $X_0(\Omega)$, we obtain
\[
\int_\Omega |\nabla u_n|^{p-2} \nabla u_n \cdot u_n \nabla \psi_\varrho \, dx
\le C \left( \int_{B_{2\varrho}(x_i)} |u_n \nabla \psi_\varrho|^p \, dx \right)^{1/p}.
\]
Since $\|\nabla \psi_\varrho\|_\infty \le C$, it follows from the dominated convergence theorem and the absolute continuity of the integral that $\int_{B_{2\varrho}(x_i)} |u_n \nabla \psi_\varrho|^p \, dx \to 0$
  as  $n \to \infty$  and  $\varrho \to 0,$ and hence
  \begin{equation*}
     \lim_{\varrho \to 0} \lim_{n \to \infty} 
\|u_n\|^{(\theta-1)p}
\int_{\Omega} |\nabla u_n|^{p-2} \nabla u_n \cdot u_n \nabla \psi_\varrho \, dx 
= 0.
  \end{equation*}
  Using \cite[Lemma 2.3]{XZZ17} we have
  \begin{equation*}
      \lim_{\varrho \to 0} \lim_{n \to \infty} \iint_{\RR^{2N}} \frac{[u_n(x)-u_n(y)]^{p-1}u_n(x)(\psi_\varrho(x)-\psi_\varrho(y))}{|x-y|^{N+sp}}=0. 
  \end{equation*}
Similarly, $\int_\Omega |u_n|^{\theta p} \psi_\varrho \, dx \to 0.$ Passing to the limit in \eqref{eq:test}, we deduce
\[
\int_\Omega \psi_\varrho \, d\nu \ge \|u_n\|^{(\theta-1)p} \int_\Omega \psi_\varrho \, d\mu +o_\varrho(1).
\]
Letting $\varrho \to 0$, we obtain $\nu_i \ge \mu_i^\theta.$
From the inequality $\mu_i \ge S \nu_i^{\frac{p}{p^*}}$, we deduce that either $\nu_i = 0$ or $\nu_i \ge S^{\frac{\theta}{1 - \frac{\theta p}{p^*}}}.$ Hence, $J$ must be finite. We now show that such concentration cannot occur. Suppose by contradiction that $\nu_i \ge S^{\theta \cdot \frac{1}{1 - \frac{\theta p}{p^*}}}$ for some $i \in J$. Then
\begin{equation*}
    \begin{aligned}
        c = I_\lambda(u_n) - \frac{1}{\theta p} \langle I_\lambda'(u_n), u_n \rangle + o_n(1)
&\ge \left( \frac{1}{\theta p} - \frac{1}{p^*} \right) \|u_n\|_{p^*}^{p^*}+ o_n(1)
\\
&\ge \left( \frac{1}{\theta p} - \frac{1}{p^*} \right)  \int_\Omega \psi_\varrho |u_n|^{p^*} dx + o_n(1).
    \end{aligned}
\end{equation*}
This is a contradiction, as passing to the limit yields
\[
c \ge \left( \frac{1}{\theta p} - \frac{1}{p^*} \right) S^{\theta \cdot \frac{1}{1 - \frac{\theta p}{p^*}}}.
\]
Therefore, no concentration occurs, and hence $u_n \to u_0$ strongly in  $L^{p^*}(\Omega).$
Since also $u_n \to u_0$ in $L^{\theta p}(\Omega)$, we obtain
\[
\lim_{n \to \infty} \|u_n\|^{\theta p} 
= \lambda \|u_0\|^{p\theta}_{p\theta}  + \|u_0\|^{p^*}_{p^*}.
\]
On the other hand, passing to the limit in $I'(u_n) = o_n(1)$, we see that $u_0$ satisfies
\[
\|u_0\|^{(\theta-1)p} (\fp u_0 +\fps u_0) = \lambda |u_0|^{\theta p - 2}u_0 + |u_0|^{p^* - 2}u_0 \quad \text{in } \Omega,
\]
and hence
\[
\|u_0\|^{\theta p} =   \lambda \|u_0\|^{p\theta}_{p\theta}  + \|u_0\|^{p^*}_{p^*}.
\]
Therefore, $\|u_n\|^{\theta p} \to \|u_0\|^{\theta p},$ 
which concludes the proof.   
\end{proof}
		\section{Multiplicity result for the sublinear case } \label{sec:sublinear}
    Along this section, we consider \eqref{m} and $1<q<p$.
    We start by recalling the concept and properties of genus, see \cite{rabinowitz1986} for more details.	
	Let $X$ be a Banach space and $\mathcal{E}$ be the class of closed and symmetric (i.e., when $A\in \mathcal{E}$ then $-A\in \mathcal{E}$). This property implies that $A$ remains invariant under reflections through the origin. Let $A\in \mathcal{E}\setminus\{0\}$, then genus of $A$ denoted by $\gamma(A)$  is defined as follows
	\[\gamma(A)=\min\{k\in \mathbb{N}: \textrm{there} \ \textrm{exists} \ \phi\in C(A;\mathbb{R}^k\setminus\{0\}), \phi(-x)=-\phi(x)\}.\]
	If there does not exists such $A$, we consider $\gamma(A)=\infty$ and we set $\gamma(\phi)=0$.
	\begin{prop}\label{genusprop}
		Let $A,B\in \mathcal{E}\setminus\{0\}$. Then
		\begin{enumerate}
			\item [(i)]if there exists $f\in C(A,B)$, odd, then $\gamma(A)\leq \gamma(B)$.
			\item [(ii)] If there exists an odd homeomorphism from $A$ onto $B$, then $\gamma(A)=\gamma(B)$.
			\item [(iii)] If $\gamma(B)<\infty$, then $\gamma(A\setminus B)\geq \gamma(A)-\gamma(B)$.
			\item [(iv)] If $\mathbb{S}^{k-1}$ is $(k-1)-$dimensional sphere, then  $\gamma(\mathbb{S}^{k-1})=k$.
			\item [(v)] If $A$ is compact, then $\gamma(A)<\infty$ and there exist $\delta>0$ and a closed and symmetric neighbourhood $N_\delta(A)=\{x\in\mathcal{E}:\dist(x,A)\leq \delta\}$ of $A$ such that $\gamma(N_\delta(A))=\gamma(A)$.
		\end{enumerate}
	\end{prop}

Note that the energy functional $I_\lambda,$ defined in \eqref{eq:energy}, is not bounded below on the whole space; thus, following the truncation argument as in \cite{peral,jdemixed}, we prove that the truncation function is bounded below and coercive. We consider the functional  
	\begin{align*}
		I_\lambda(u)&=\frac{a}{p}\|u\|^p+\frac{b}{p\theta}\|u\|^{p\theta}-\frac{\lambda}{q}\|u\|_q^q-\frac{1}{p^*}\|u\|_{p^*}^{p^*}\\
		&\geq \frac{a}{p}\|u\|^p+\frac{b}{p\theta}\|u\|^{p\theta}-\frac{\lambda}{q}\|u\|_q^q-\frac{1}{p^*}\|u\|_{p^*}^{p^*}\\
		&\geq \frac{a}{p}\|u\|^p+\frac{b}{p\theta}\|u\|^{p\theta}-\lambda\frac{C_q}{q}\|u\|^q-\frac{1}{p^*}S^{-p^*/p}\|u\|^{p^*}:=h_\lambda(\|u\|),
	\end{align*}where
	\[h_\lambda(t)=\frac{a}{p}t^{p}+\frac{b}{p\theta}t^{p\theta}-\frac{\lambda C_q}{q}t^q-\frac{S^{-p^*/p}}{p^*}t^{p^*},  t\in [0,\infty).\]
	Let us fix $R_1>0$ sufficiently small, such that $\frac{a}{p}R_1^p+\frac{b}{p\theta}R_1^{p\theta}-\frac{S^{-p^*/p}}{p^*}R_1^{p^*}>0,$
and define
	\begin{equation}\label{l0}
		\lambda_0=\frac{q}{2C_qR_1^q}\left(\frac{a}{p}R_1^p+\frac{b}{p\theta}R_1^{p\theta}-\frac{S^{-p^*/p}}{p^*}R_1^{p^*}\right)>0,
	\end{equation} 
	so that $h_{\lambda_0}(R_1)>0.$ Set $R_0=\max\{t\in (0, R_1):h_{\lambda_0}(t)\leq 0\}.$
 As $q<p,$ we see that $h_{\lambda_0}(t)<0$ for $t\to 0^+$ and considering $h_{\lambda_0}(R_1)>0$, we have that $h_{\lambda_0}(R_0)=0$. \\
 Choose $\phi\in C^\infty_0([0,\infty))$, such that $0\leq \phi(t)\leq 1$ and $\phi(t)=1$ for $t\in [0,R_0]$ and $\phi(t)=0$ for $t\in [R_1,\infty)$. If we consider the truncated functional
	\[\widetilde{I}_\lambda(u)=\frac{a}{p}\|u\|^p+\frac{b}{p\theta}\|u\|^{p\theta}-\frac{\lambda}{q}\|u\|^q_q-\frac{\phi(\|u\|^p)}{p^*}\|u\|^{p^*}_{p^*}, u\in X_0(\Omega),\] then it is easy to see that  $\widetilde{I}_\lambda(u)\to \infty$ as $\|u\|\to\infty,$ i.e. $\widetilde{I}_\lambda$ is coercive. Moreover, we infer that $\widetilde{I}_\lambda$ is bounded below.
	
	\begin{lem}\label{pscneg}
		There exists $\lambda^*>0$ such that, for any $\lambda\in(0,\lambda^*)$, then we have
		\begin{enumerate}
			\item[(i)]  if $\widetilde{I}_\lambda(u)\leq 0$ then $\|u\|<R_0$ and $\widetilde{I}_\lambda(v)=I_\lambda(v)$ for any $v\in B_u(0)$;
			\item[(ii)] $\widetilde{I}_\lambda$ satisfies $(PS)_c$ condition for any $c<0$.
		\end{enumerate}
	\end{lem}
	\begin{proof}
		Let us consider $\lambda_1^*=\frac{q}{pC_q}R_1^{p-q},$ and choose $\lambda_2^*$ sufficiently small so that 
		\[\left(\frac{1}{p}-\frac{1}{p^*}\right) (aS)^{N/p}-{\lambda^*_2}^{\frac{p\theta}{p\theta-q}}\left(\frac{p\theta-q}{p^*pq\theta}\right)\frac{\left((p^*-p)|\Omega|^\frac{p^*-q}{p^*}S^{-q/p}\right)^\frac{p\theta}{p\theta-q}}{\left(b(p^*-p\theta)\right)^\frac{q}{p\theta-q}}>0.\]
		Moreover, set $\lambda^*\leq \min\{\lambda_0,\lambda_1^*,\lambda_2^*\}$, where $\lambda_0$ is defined in \eqref{l0} and fix $\lambda\in(0,\lambda^*)$.
\\
	 First we prove $(i.)$ Assume that $\widetilde{I}_\lambda(u)\leq 0$. If $\|u\|\leq R_1$, 
		\[\widetilde{I}_\lambda(u)\geq \frac{a}{p}\|u\|^p+\frac{b}{p\theta}\|u\|^{p\theta}-\frac{\lambda C_q}{q}\|u\|^q:=g_\lambda(\|u\|),\] by Sobolev embedding, the continuous function
		\[g_\lambda(t)=\frac{a}{p}t^p+\frac{b}{p\theta}t^{p\theta}-\frac{\lambda C_q}{q}t^q, \text{for }t\geq 0,\] admits just two roots $t_0=0$ and $t_\lambda=\left(\lambda pC_p/q\right)^{1/(p-q)},$ with $h_\lambda(t)\to \infty$ as $t\to \infty$ because $q<p$. Since, $R_1>t_\lambda$ thanks to $\lambda<\lambda^*_1$, we get $0\geq \widetilde{I}_\lambda(u)>0$, which is a contradiction.
        \\
		When $\|u\|<R_1$, since $0\leq \phi(t)\leq 1$ and $\lambda<\lambda_0$, we get $0\geq \widetilde{I}_\lambda(u)\geq g_\lambda(\|u\|)>g_{\lambda_0}(\|u\|),$
 which implies that $\|u\|<R_0$, follows from  $R_0$. Furthermore, by continuity of $\widetilde{I}_\lambda$ there exists a small neighbourhood $U\subset B_{R_0}(0)$ of $u$ such that $\widetilde{I}_\lambda(v)<0$ for any $v\in U$. Since, $I_\lambda(v)=\widetilde{I}_\lambda(v)$ for any $v\in U$, we can conclude the proof of part $(i)$.
\\
Next we focus on $(ii).$ Let $c<0$ and $\{u_n\}_n\subset X_0(\Omega)$ such that \eqref{psc} holds. Then for large $n $ we can assume that $\widetilde{I}_\lambda(u)=I_\lambda(u_n)$ and $\widetilde{I}^{'}_{\lambda}(u_n)=I^{'}_\lambda(u_n).$ Using the  coercivity of $\widetilde{I}_\lambda$ we deduce  that $\{u_n\}_n\subset X_0(\Omega)$ is bounded.  Now, applying {Lemma \ref{sublinearcompactness}} under the assumption that $\lambda<\lambda_2^*$, we complete the proof.
	\end{proof}
	\begin{lem}\label{genus}
		Let $\lambda>0$ and $k\in \mathbb{N}$. Then, there exists $\varepsilon=\varepsilon(\lambda,k)>0$ such that $\gamma(\widetilde{I}^{-\varepsilon}_\lambda
		)\geq k,$ where $\widetilde{I}^{-\varepsilon}_\lambda=\{u\in X: \widetilde{I}_\lambda(u)\leq -\varepsilon\}$.
	\end{lem}
	\begin{proof}
		Fix $\lambda>0$ and  $k\in \mathbb{N}$. We can consider $\Gamma_k$ a $k-$dimensional vectorial subspace of $X_0(\Omega)$. Then $\|\cdot\|, \|\cdot\|_q$ are equivalent in $\Gamma_k$, so that there exists  $C(k)>0$ such that $C(k)\|u\|^q\leq \|u\|^q_q$ for any $u\in \Gamma_k$ and consequentiality for any $u\in \Gamma_k$
		with $\|u\|\leq R_0$, we have that
		\[\widetilde{I}_\lambda(u)=I_\lambda(u)\leq \frac{a}{p}\|u\|^p+\frac{b}{p\theta}\|u\|^{p\theta}-\frac{\lambda C(k)}{q}\|u\|^q.\] Define a map
		\[j(t)=\frac{a}{p}t^p+\frac{b}{p\theta}t^{p\theta}-Ct^q= t^q\left(\frac{a}{p}t^{p-q}+\frac{b}{p\theta}t^{p\theta-q}-C\right).\] Observe that $j(t)\to 0^+$ as $t\to 0^+, j(t)\to \infty$  as $t\to \infty$ and $j'(t)>0$ for any $t>0$. Then, there exists a  unique $t_0$ such that $j(t_0)=C$. Now considering $t<t_0$, assume  $\rho>0$, such that
		$\rho<\min\{R_0, t_0\}$ and let $S_\rho=\{u\in \gamma_k:\|u\|=\rho\}$. Clearly $S_\rho$ is homeomorphic to the $(k-1)-$dimensional sphere $\mathbb{S}^{k-1}$. Moreover, for any such $u\in S_\rho$ we can conclude that  $\widetilde{I}_\lambda(u)<0$, with the above particular choice of $\rho$. Therefore, we can find a constant $\varepsilon=\varepsilon(\lambda,k)>0$ such that $\widetilde{I}_\lambda(u)<-\varepsilon$ for any $u\in S_\rho$. As a consequence, we have $S_\rho\subset\widetilde{I}^{-\varepsilon}_\lambda\setminus\{0\}$. Following the parts $(iii)$ and $(iv)$ of the Proposition \ref{genusprop}, we get that 
		\[\gamma(\widetilde{I}^{-\varepsilon}_\lambda)\geq \gamma(S_\rho)=k,\]
		which completes the proof. 
	\end{proof}
	Set the number 
	$$c_k=\inf_{A\in \sum_{k}}\sup_{u\in A}\widetilde{I}_\lambda(u),$$
with 
	\[\sum_{k}=\{A\subset X_0(\Omega): A \ \textrm{is} \ \textrm{closed}, \ \ \textrm{symmetric} \ \textrm{such} \ \textrm{that} \ 0\not\in A \ \textrm{and} \ \gamma(A)\geq k \},\]and \[K_c=\{u\in X_0(\Omega):\widetilde{I}^{'}_{\lambda}(u)=0 \ \textrm{and} \ \widetilde{I}_\lambda(u)=c\}.\] Clearly, $c_{k}\leq c_{k+1}$ for any $k\in \mathbb{N}$.

	\begin{lem}\label{infty}
		Let $\lambda>0$ and $k\in \mathbb{N}$. Therefore, $c_k<0$. Moreover, consider  $\lambda\in (0,\lambda^*)$, with $\lambda^*$ as in Lemma \ref{pscneg}. Then, if  $c=c_k=c_{k+1}=...=c_{k+s}$ for some $s\in \mathbb{N}$, we have $\gamma(K_c)\geq s+1$.
	\end{lem}
	\begin{proof}
		By Lemma \ref{genus}, we have  $\gamma(\widetilde{I}^{-\varepsilon}_\lambda)\geq k$. Since $\widetilde{I}_\lambda$ is continuous, even and $\widetilde{I}^{-\varepsilon}_\lambda\in \sum_{k}$. Because $\widetilde{I}_\lambda(0)=0$, we have $c_k\leq -\varepsilon(k)<0$, for any $k$. Using the fact that $\widetilde{I}_\lambda$ is bounded below, we have $0>c_k>-\infty$ for any $k$.
		\\
		In order to proof the remaining part fixed $\lambda\in (0,\lambda^*)$ and $k\in \mathbb{N}$. As $c=c_k=c_{k+1}=...=c_{k+r}<0$, $\widetilde{I}_\lambda$ satisfies the $(PS)_c$ condition in $K_c$, and consequently $K_c$ is compact. If $\gamma(K_c)\leq s$, then from Proposition \ref{genusprop}, there exists $\delta>0$ such that $\gamma(N_\delta(K_c))=\gamma(K_c)$. By deformation lemma (see, \cite{jdemixed}, Proposition 3.2),  there exists an odd homeomorphism $\eta:X\to X$ such that $\eta(\widetilde{I}_{\lambda}^{c+\varepsilon}\setminus N_\delta(K_c))\subset \widetilde{I}^{c-\varepsilon}_\lambda$. Since $c=c_{k+s}$, there exists $A\in \sum_{k+s}$ such that $\sup_{u\in A}\widetilde{I}_\lambda(u)<c+\varepsilon$, equivalently $A\subset\widetilde{I}_{\lambda}^{c+\varepsilon}$ and 
		\begin{equation}\label{genp}
			\eta(A\setminus N_\delta(K_c))\subset\eta (\widetilde{I}^{c+\varepsilon}_{\lambda}-N_\delta(A))\subset \widetilde{I}^{c-\varepsilon}_\lambda.
		\end{equation} As $\gamma(\eta(\overline{A\setminus N_\delta(K_c)}))\geq \gamma(\overline{A\setminus N_\delta(K_c)})\geq \gamma(A)-\gamma(N_\delta(K_c))\geq k$, therefore, $\eta(\overline{A\setminus N_\delta(K_c)})\in \sum_{k}$ and thus we have $\sup_{u\in \eta(\overline{A\setminus N_\delta(K_c)})}\widetilde{I}_\lambda(u)\geq c_k=c$, which contradicts \eqref{genp}. Thus, $\gamma(K_c)\geq s+1$. 
	\end{proof}
	
\begin{proof}[Proof of the Theorem \ref{inftysoln}]	
Suppose $\lambda\in (0,\lambda^*)$. As $c_k<0$, it follows from Lemma \ref{pscneg} that $\widetilde{I}_{\lambda}$ satisfy $(PS)_{c_{k}}$. Thus, $c_k$ is a critical value of $\widetilde{I}_\lambda$ for any $k\in \mathbb{N}$.

Now, if $-\infty<c_1<c_2<...<c_k<c_{k+1}<...$, then the functional $\widetilde{I}_\lambda$ has infinitely many critical values. If not, then there exists $k,s\in \mathbb{N}$ such that $c=c_k=c_{k+1}=...=c_{k+m}$. Then using Lemma \ref{infty}, $\gamma(K_c)>1$ and therefore, the set $K_c$ has infinitely many critical values for $\widetilde{I}_\lambda$. From Lemma \ref{pscneg} $(ii)$, $\widetilde{I}_\lambda=I_\lambda$ and so with $1<q<p$ the problem \eqref{p} has infinitely many solutions. This completes the proof of the Theorem \ref{inftysoln}.
\end{proof}

To prove Remark \ref{gsneg}, we first need the following lemma. 
    
\begin{lem}\label{gmt}
Let $a,b>0$, $1<q<2$ and $N\ge4$. Then there exist
$\lambda_0>0$ and ${R},{\rho}>0$ such that, for any
$\lambda\in(0,\lambda_0)$, we have
\begin{equation}\label{gmty}
I_\lambda(u)|_{u\in S_R}\ge \rho
\quad\text{and}\quad
\inf_{u\in B_R}I_\lambda(u)<0,
\end{equation}
where
\[
S_R=\{u\in H_0^1(\Omega):\|u\|=R\},
\qquad
B_R=\{u\in H_0^1(\Omega):\|u\|\le R\}.
\]
\end{lem}
\begin{proof}
By the Hölder inequality and \eqref{bsc}, we have
\begin{equation}\label{hbdd}
\|u\|_q^q
\le
\|u\|_{2^*}^{q}
|\Omega|^{\frac{2^*-q}{2^*}}
\le
|\Omega|^{\frac{2^*-q}{2^*}}
S^{-\frac q2}\|u\|^q.
\end{equation}
It follows from \eqref{bsc} and \eqref{hbdd} that
\begin{align}
I(u)
&=
\frac a2\|u\|^2
+\frac b4\|u\|^4
-\frac{\lambda}{q}\|u\|_q^q -\frac{1}{2^*}\|u\|_{2^*}^{2^*}\,dx
\nonumber\\
&\ge
\frac a2\|u\|^2
+\frac b4\|u\|^4
-\frac{\lambda}{q}
|\Omega|^{\frac{2^*-q}{2^*}}
S^{-\frac q2}
\|u\|^q-\frac{S^{-2^*/2}}{2^*}\|u\|^{2^*}.
\end{align}
When $N=4$, we have
\[
I_\lambda(u)
\ge
\|u\|^q
\left(
\frac a2\|u\|^{2-q}
+
\frac{bS^2-1}{4S^2}\|u\|^{4-q}
-
\frac{\lambda}{q}
|\Omega|^{\frac{4-q}{4}}
S^{-\frac q2}
\right).
\]
In case
$0<1\le bS^2$,
we can easily obtain that $I$ is coercive.
Obviously, there exist
$R_1,\widetilde{\lambda},\rho>0$
such that
\[
I(u)|_{u\in S_{R_1}}\ge \rho
\]
for any
$\lambda\in(0,\widetilde{\lambda})$.
On the other hand, when
$bS^2<1$,
for $t>0$, let
\[
g(t)
=
\frac a2 t^{2-q}
+
\frac{bS^2-1}{4S^2}t^{4-q}.
\]
Then
\[
g'(t)
=
t^{1-q}
\left[
\frac{a(2-q)}2
-
\frac{(1-bS^2)(4-q)}{4S^2}
t^2
\right].
\]
Moreover, letting
$g'(t)=0$,
we obtain
\[
t_{\max}
=
\sqrt{
\frac{2aS^2(2-q)}
{(1-bS^2)(4-q)}
},
\]
such that
\[
\max_{t>0}g(t)
=
g(t_{\max})
=
\frac{a}{4-q}
\left[
\frac{2aS^2(2-q)}
{(1-bS^2)(4-q)}
\right]^{\frac{2-q}{2}}.
\]
Thus, choosing
\[
R_2=t_{\max},
\qquad
\widetilde{\lambda}
=
qS^{q/2}
|\Omega|^{-\frac{4-q}{4}}
g(t_{\max}),
\]one has
$I(u)|_{u\in S_{R_2}}
\ge \rho$ for any
$\lambda\in(0,\widetilde{\lambda})$.
Therefore,  there exist
$R,\lambda_*,\rho>0$
such that
\[
I(u)|_{u\in S_R}\ge\rho
\]
for any
$\lambda\in(0,\lambda_*)$.
Since $1<q<2$, obviously, it
$0$ is a local maximum of $I_\lambda$ in
$X_0(\Omega)$.
Hence,
$\inf_{u\in B_R}I(u)<0.$

When $N\ge5$,  we have that
$I_\lambda$ is coercive.
Thus, we can easily obtain that there exists
$R,\lambda_0,\rho>0$
such that
$I_\lambda(u)|_{u\in S_R}\ge\rho$
for any
$\lambda\in(0,\lambda_*)$
and
$
\inf_{u\in B_R}I_\lambda(u)<0.
$
This completes the proof.
\end{proof}
\begin{proof}[{Proof of Remark \ref{gsneg}}:]
Let $0<\lambda<\lambda_0$. From \eqref{gmty}, we have
\begin{equation}\label{gmc}
\left\{
\begin{aligned}
&\frac{a}{2}\|u\|^{2}
+\frac{b}{4}\|u\|^{4}
-\frac{\mu}{2^*}\|u\|_{2^*}^{2^*}
\ge 2\rho,\quad \text{for any }u\in S_R,\\
&I_\lambda(u)\ge \rho,\quad \text{for any }u\in S_R,\\
&\frac{a}{2}\|u\|^{2}
+\frac{b}{4}\|u\|^{4}
-\frac{\mu}{2^*}\|u\|_{2^*}^{2^*}\,dx
\ge 0,\quad \text{for any }u\in B_R,
\end{aligned}
\right.
\end{equation}
and there exists $\{u_n\}_n\subset B_R$ such that
\[
\lim_{n\to\infty}I(u_n)=\inf_{u\in B_R}I(u).
\]
Obviously, $\{u_n\}_n$ is bounded in $X_0(\Omega)$.
Since $I_\lambda(u)=I_\lambda(|u|)$, without loss of generality, we can assume that
$u_n\ge0$.
Going if necessary to a subsequence, still denoted by $\{u_n\}_n$,
there exists $u_*\in X_0(\Omega)$ with $u_*\ge0$ such that

\begin{equation}\label{wlimit}
\left\{
\begin{aligned}
u_n &\rightharpoonup u_*,
&&\text{weakly in }X_0(\Omega),\\
u_n &\to u_*,
&&\text{strongly in }L^s(\Omega),\quad 1\le s<2^*,\\
u_n(x)&\to u_*(x),
&&\text{a.e. in }\Omega,
\end{aligned}
\right.
\end{equation}
Since $B_R$ is a closed and convex set, one has $u_*\in B_R$.
Now, we shall prove
\[
I_\lambda(u_*)=\inf_{u\in B_R}I_\lambda(u).
\]
Indeed, we only need to prove that $u_n\to u_*$ in
$X_0(\Omega)$.
Assume
$w_n=u_n-u_*,$
we need prove $\|w_n\|\to0$ as $n\to\infty$.
Without loss of generality, we denote
$\lim_{n\to\infty}\|w_n\|=l.$
From \eqref{wlimit}, one obtains
\begin{equation}\label{wl1}
\lim_{n\to\infty}
\|u_n\|_{q}^{q}
=
\|u_*\|_{q}^{q}
\end{equation}
\begin{equation}\label{wl2}
\|u_n\|^2
=
\|w_n\|^2+\|u_*\|^2+o(1),
\end{equation}
\begin{equation}\label{wl3}
\|u_n\|^4
=
\|w_n\|^4
+\|u_*\|^4
+2\|w_n\|^2\|u_*\|^2
+o(1).
\end{equation}
By Br\'ezis--Lieb Lemma, one has
\begin{equation}\label{BL}
\|u_n\|_{2^*}^{2^*}
=\|w_n\|_{2^*}^{2^*}
+
\|u_*\|_{2^*}^{2^*}
+o(1).
\end{equation}
From \eqref{gmc} and
$\inf_{u\in B_R}I(u)<0,$
it follows that there exists $\varepsilon_0>0$ such that
$\|u_n\|\le R-\varepsilon_0.$
Consequently, from \eqref{wl2} and $u_*\in B_R$, we get
$w_n\in B_R$ for $n$ large enough.
By \eqref{wl2} again, we have
\begin{equation}\label{nonneg}
\frac{a}{2}\|w_n\|^2
+\frac{b}{4}\|w_n\|^4
-\frac{1}{2^*}
\|w_n\|_{2^*}^{2^*}
\ge0.
\end{equation}
Thus, it follows from \eqref{wl1}-\eqref{nonneg} that
\begin{align*}
\inf_{u\in B_R}I(u)
&=
\lim_{n\to\infty}I(u_n)\\
&=
I_\lambda(u_*)
+\lim_{n\to\infty}
\left[
\frac{a}{2}\|w_n\|^2
+\frac{b}{4}\|w_n\|^4
+\frac{b}{2}\|w_n\|^2\|u_*\|^2
-\frac{1}{2^*}
\|w_n\|_{2^*}^{2^*}
\right]\\
&\ge
I_\lambda(u_*)
+\lim_{n\to\infty}
\frac{b}{2}\|w_n\|^2\|u_*\|^2\\
&\ge
I_\lambda(u_*).
\end{align*}
According to the definition of
$\inf_{u\in B_R}I(u)$, one has
$I_\lambda(u_*)\ge\inf_{u\in B_R}I_\lambda(u).$
Therefore,
$
I_\lambda(u_*)=\inf_{u\in B_R}I_\lambda(u).$ Since the  functional $I_\lambda$ is coercive and bounded from below on $X_0(\Omega)$, it follows that $\inf_{u\in B_R}I_\lambda(u)=\inf_{u\in X_0(\Omega)}I_\lambda(u)$. 
Thus, because $I_\lambda(u_*)<0$, we obtain a non-trivial nonnegative solution for the problem \eqref{p} for any $\lambda\in (0,\lambda_0)$.
The proof of Remark \ref{gsneg} is complete.
\end{proof}

	\section{Multiplicity result for the linear case (the degenerate situation)}\label{sec:degenerate}
   In this section, we assume the degenerate setting \eqref{md} and $1<p<N<q=p\theta<p^*$. We establish a multiplicity result for problem \eqref{p} when the parameter $\lambda$ lies in a left neighborhood of an eigenvalue associated with \eqref{eigen}. Let $\{\lambda_n\}_{n}$ denote the corresponding sequence of eigenvalues. 

First we recall some definitions and theorems from the classical cohomological index theory.
Let $E$ be a Banach space, and let $\mathcal{B}$ denote the class of symmetric subsets of $E \setminus \{0\}$. For any $X \in \mathcal{B}$, define $\overline{X} = X/\mathbb{Z}_2$ as the quotient space obtained by identifying $u$ with $-u$. Let $g : \overline{X} \to \mathbb{RP}^\infty$
be the classifying map, and let 
$g^* : H^*(\mathbb{RP}^\infty) \to H^*(\overline{X})$
be the induced homomorphism on the Alexander–Spanier cohomology rings. The $\mathbb{Z}_2$-cohomological index of $X$ is defined by
\[
i(X) :=
\begin{cases}
\sup \{ k \in \mathbb{N} : g^*(\omega^{k-1}) \neq 0 \}, & \text{if } X \neq \emptyset, \\
0, & \text{if } X = \emptyset,
\end{cases}
\]
where $\omega \in H^1(\mathbb{RP}^\infty)$ is the generator of the polynomial ring $H^*(\mathbb{RP}^\infty) = \mathbb{Z}_2[\omega]$. We recall some basic properties of the cohomological index (see \cite[Propositions 2.12 and 2.14]{PAO10}).
\begin{prop}\label{prop:abstract}
The index $i : \mathcal{B} \to \mathbb{N} \cup \{0, \infty\}$ satisfies the following properties
\begin{enumerate}
\item[(i)] If $h : X \to Y$ is an equivariant map (in particular, if $X \subset Y$), then $i(X) \le i(Y)$, and equality holds if $h$ is an equivariant homeomorphism;

\item[(ii)] If $W$ is a normed linear space and $X \subset W$ is symmetric with $0 \notin X$, then $i(X) \le \dim(W)$;

\item[(iii)] If $U$ is a bounded, closed, symmetric neighborhood of the origin in a normed linear space $W$, then $i(\partial U) = \dim(W)$;

\item[(iv)] If $X = U \cup (-U)$ with $U \cap (-U) = \emptyset$, then $i(X) = 1$. In particular, $i(X) = 1$ if $X$ is finite;

\item[(v)] If $X$ is compact, then $i(X) < \infty$.
\end{enumerate}
\end{prop}
Next, we recall an abstract critical point theorem for an even functional $\Phi \in C^1(E,\mathbb{R})$. For $r > 0$, define
\[
S_r := \{u \in E : \|u\| = r\}.
\]
Let $\Gamma$ denote the group of odd homeomorphisms of $E$ that coincide with the identity outside $\Phi^{-1}(0,d)$ for some $0 < d \le \infty$. The pseudo-index of $X \in \mathcal{B}$ associated with $i$, $S_r$, and $\Gamma$ is defined by
\[
i_r^*(X) := \min_{\gamma \in \Gamma} i\big(\gamma(X) \cap S_r\big).
\]
\begin{prop}\cite[Theorem 2.2]{PSY16}\label{prop:abst}
Let $A_0, B_0 \subset S_1$ be symmetric sets such that $A_0$ is compact in $E$ and $B_0$ is closed in $E$. Assume that $i(A_0) \ge k + m,$ and $i(S_1 \setminus B_0) \le k$ for some integers $k \ge 0$ and $m \ge 1$. Suppose there exist $b \in \mathbb{R}$ and $R > r > 0$ such that
\[
\sup_{u \in A} \Phi(u) \le 0 < \inf_{u \in B} \Phi(u), \qquad \sup_{u \in X} \Phi(u) < b,
\]
where $A := \{Ru : u \in A_0\}, \; B := \{ru : u \in B_0\}, \; X := \{tu : u \in A,\ t \in [0,1]\}.$
For $j = k+1, \dots, k+m$, define $\mathcal{B}_j^* := \{ M \in \mathcal{B} : M \text{ is compact and } i_r^*(M) \ge j \},$ 
and set
\[
c_j^* := \inf_{M \in \mathcal{B}_j^*} \sup_{u \in M} \Phi(u).
\]
Then
\[
\inf_{u \in B} \Phi(u) \le c_{k+1}^* \le \cdots \le c_{k+m}^* \le \sup_{u \in X} \Phi(u),
\]
and in particular $0 < c_j^* < b$. Moreover, if $\Phi$ satisfies the $(PS)_c$ condition for any $c \in (0,b)$, then each $c_j^*$ is a critical value of $\Phi$, and there exist $m$ distinct pairs of corresponding critical points.
\end{prop}
Let us set $A_{p\theta}, B_{p\theta} \in C\big(X_0(\Omega); (X_0(\Omega))^*\big)$ as
\begin{equation}
    \langle A_{p\theta} u,\varphi \rangle= p\theta\|u\|^{p(\theta-1)}(\mathfrak{A}_p(u,\varphi)+\mathcal{A}_p(u,\varphi,\mathbb{R}^{2N}))
\end{equation}
and
\begin{equation}
    \langle B_{p\theta} u,\varphi \rangle= p\theta \int_{\Omega} |u|^{p\theta-2}u\varphi\; dx 
\end{equation}
for any $u,\varphi\in X_0(\Omega),$ respectively. Inspired by \cite[Chapter 1]{PAO10} we have the following properties.
\begin{lem}
The operator $A_{p\theta}$ satisfies the following properties
\begin{enumerate}
\item[(A$_1^*$)] $A_{p\theta}$ is $(p\theta-1)$-homogeneous and odd;
\item[(A$_2^*$)] $A_{p\theta}$ is uniformly positive, i.e., there exists a constant $c_0 > 0$ such that
\[
\langle A_{p\theta}(u), u \rangle \ge c_0 \|u\|_{X_0}^{p\theta} \quad \text{for any } u \in X_0;
\]
\item[(A$_3^*$)] $A_{p\theta}$ is a potential operator;
\item[(A$_4^*$)] $A_{p\theta}$ is of type $(S)$, that is, if $\{u_n\}_n \subset X_0$ satisfies
\[
u_n \rightharpoonup u \ \text{in } X_0 \quad \text{and} \quad \langle A_{p\theta}(u_n), u_n - u \rangle \to 0,
\]
then $\{u_n\}_n$ admits a subsequence converging strongly to $u$ in $X_0$;

\item[(A$_5^*$)] $A_{p\theta}$ is strictly monotone, i.e.,
\[
\langle A_{p\theta}(u) - A_{p\theta}(v), u - v \rangle > 0 \quad \text{for any } u, v \in X_0,\ u \neq v,
\]
and equality holds if and only if $u = v$.
\end{enumerate}
\end{lem}
\begin{proof}
   We prove only the (A$_5^*$), as the remaining statements follow from arguments analogous to those in \cite[Lemma 4.3]{jdemixed}. By H\"older's inequality we have
   \begin{equation}
       \langle A_{p\theta} u,v \rangle\leq p\theta\|u\|^{p(\theta-1)}(\|\nabla u\|_p^{p-1}\|\nabla v\|_p+[u]_{s,p}^{p-1}[v]_{s,p})\leq p\theta \|u\|^{p\theta-1}\|v\|.
   \end{equation}
   Hence
   \begin{equation}
       \begin{aligned}
           \langle A_{p\theta} u-A_{p\theta} v,u-v \rangle &\geq p\theta(\|u\|^{p\theta}-\|u\|^{p\theta-1}\|v\|-\|v\|^{p\theta-1}\|u\|+\|v\|^{p\theta})
           \\
           & =p\theta(\|u\|^{p\theta-1}-\|v\|^{p\theta-1})(\|u\|-\|v\|)\geq 0.
       \end{aligned}
   \end{equation}
   Thus, if $\langle A_{p\theta}(u) - A_{p\theta}(v),\, u - v \rangle = 0,$
then $\|u\| = \|v\|.$
   So, we get $\langle A_{p\theta}(u), u \rangle = p\theta \|u\|^{p\theta},$ and $\langle A_{p\theta}(v), v \rangle = p\theta \|v\|^{p\theta}.$
Moreover,
\[
\langle A_{p\theta}(u), u \rangle 
= p\theta \|u\|^{p\theta-1} \|u\|
\ge p\theta \|u\|^{p\theta-1} \|v\|
\ge \langle A_{p\theta}(u), v \rangle,
\]
which implies $\langle A_{p\theta}(u), u - v \rangle \ge 0.$
Similarly
\[
\langle A_{p\theta}(v), v \rangle 
= p\theta \|v\|^{p\theta-1} \|v\|
\ge p\theta \|v\|^{p\theta-1} \|u\|
\ge \langle A_{p\theta}(v), u \rangle,
\]
and hence $\langle A_{p\theta}(v), v - u \rangle \ge 0.$
If $\langle A_{p\theta}(u) - A_{p\theta}(v),\, u - v \rangle = 0,$
then $\langle A_{p\theta}(u), u - v \rangle + \langle A_{p\theta}(v), v - u \rangle = 0.$
Hence, we obtain
\[
\langle A_{p\theta}(u), u - v \rangle = 0 
\quad \text{and} \quad 
\langle A_{p\theta}(v), v - u \rangle = 0.
\]
In particular, since $\|u\| = \|v\|$, it follows that
\begin{equation}
    \begin{aligned}
        \langle A_{p\theta}(u), v \rangle 
&= p\theta \|u\|^{p(\theta-1)}\left[
\mathfrak{A}_{p}(u,v) 
+ \mathcal{A}_{p}(u,v,\mathbb{R}^{2N})
\right]
\\
&= p\theta \|u\|^{p(\theta-1)} \left[
\int_{\Omega} |\nabla u|^{p-1} |\nabla v| \, dx 
+ \iint_{\mathbb{R}^{2N}} \frac{|u(x)-(u(y)|^{p-1}}{|x-y|^{N+ps}}\,|v(x)-v(y)|\,dx\,dy
\right]
\\
&= p\theta \|u\|^{p\theta-1} \|v\|.
    \end{aligned}
\end{equation}
From this, we deduce
\begin{equation}
    \begin{aligned}
        &0 \ge  \Big( \mathfrak{A}_p(u,v)
- \int_{\Omega}|\nabla u|^{p-1} |\nabla v|\,dx \Big) 
\\&= \iint_{\mathbb{R}^{2N}} \frac{|u(x)-(u(y)|^{p-1}}{|x-y|^{N+ps}}\,|v(x)-v(y)|\,dx\,dy -\mathcal{A}_{p}(u,v,\mathbb{R}^{2N}) \ge 0.
    \end{aligned}
\end{equation}
Consequently,
\begin{equation}
\int_{\Omega} \Big( |\nabla u|^{p-2} \nabla u \cdot \nabla v 
- |\nabla u|^{p-1} |\nabla v| \Big)\,dx = 0.
\label{eq:aptheta-equality}
\end{equation}
The remainder of the argument proceeds along the same lines as in \cite[pp.~515--516]{jdemixed}.
\end{proof}

\begin{lem}
The operator $B_{p\theta}$ satisfies the following properties
\begin{enumerate}
\item[(B$_1^*$)] $B_{p\theta}$ is $(p\theta - 1)$-homogeneous and odd;
\item[(B$_2^*$)] $B_{p\theta}$ is strictly positive, i.e.,
\[
\langle B_{p\theta}(u), u \rangle > 0 \quad \text{for any } u \in X_0 \setminus \{0\};
\]
\item[(B$_3^*$)] $B_{p\theta}$ is a compact potential operator.
\end{enumerate}
\end{lem}
The proof of the above lemma follows from arguments similar to those in \cite[Lemma  4.4]{jdemixed}, suitably adapted to the Kirchhoff operator. Let us define 
\[
I_p(u) := \|u\|_{X_0}^{p\theta} \quad \text{and} \quad J_p(u) := \|u\|_{p\theta}^{p\theta},
\]
respectively. Define the functional
\[
\Phi(u) := \frac{1}{J_p(u)} , \quad u \in X_0 \setminus \{0\},
\]
and consider its restriction $\widetilde{\Phi}$ as
\[
\widetilde{\Phi}=\Phi|_{\mathcal{N}}\text{ where }\mathcal{N} := \{u \in X_0 : I_p(u) = 1\}.
\]
It is well known that $\mathcal{N}$ is a complete $C^1$-manifold whenever $p > 1$. Let $\mathcal{F}$ denote the class of symmetric subsets of $\mathcal{N}$. For any $k \in \mathbb{N}$, define
\begin{equation}
\lambda_k := \inf_{M \in \mathcal{F}_k} \sup_{u \in M} \Phi(u), 
\quad \text{where} \quad 
\mathcal{F}_k := \{ M \in \mathcal{F} : i(M) \ge k \}.
\label{eq:lambdak}
\end{equation}
Using the standard notation for sublevel and superlevel sets,
\[
\widetilde{\Phi}^a := \{u \in \mathcal{N} : \widetilde{\Phi}(u) \le a\}, 
\quad 
\widetilde{\Phi}_a := \{u \in \mathcal{N} : \widetilde{\Phi}(u) \ge a\}, 
\quad a \in \mathbb{R},
\]
we can establish the following properties of the sequence $\{\lambda_k\}_k$ using the aforementioned lemmas and \cite[Theorem 4.6]{PAO10}
\begin{lem}\label{lem:ev}
The sequence $\{\lambda_k\}_{k}$ is nondecreasing and consists of eigenvalues of problem \eqref{eigen}. Moreover, the following properties hold
\begin{enumerate}
\item[(i)] If $\lambda_k = \cdots = \lambda_{k+m-1} = \lambda,$
then $i(E_\lambda) \ge m$, where $E_\lambda := \{u \in \mathcal{N} : \widetilde{\Phi}'(u) = 0 \ \text{and} \ \widetilde{\Phi}(u) = \lambda\};$
\item[(ii)] The first eigenvalue satisfies
\[
\lambda_1 = \min_{u \in \mathcal{N}} \widetilde{\Phi}(u) 
= \min_{u \neq 0} \frac{I_p(u)}{J_p(u)};
\]
\item[(iii)] One has $i(\mathcal{N} \setminus \widetilde{\Phi}^{\lambda_k}) < k \le i(\widetilde{\Phi}^{\lambda_k}).$
Moreover, if $\lambda_k < \lambda < \lambda_{k+1}$, then
\[
i(\widetilde{\Phi}^{\lambda_k}) = i(\mathcal{N} \setminus \widetilde{\Phi}_{\lambda_{k+1}}) = i(\widetilde{\Phi}^\lambda) = k;
\]

\item[(iv)] $\lambda_k \to \infty$ as $k \to \infty$.
\end{enumerate}
\end{lem} 
We now observe that $\lambda_1 > \frac{S}{|\Omega|^{1 - \frac{\theta p}{p^*}}}.$
Indeed, let $\varphi_1$ be an eigenfunction associated with $\lambda_1$. It is known that the Sobolev constant $S$ is not attained by $\varphi_1$. Hence, by Hölder's inequality, we obtain
\[
\|\varphi_1\|_{p\theta}^{p\theta}
\le |\Omega|^{1 - \frac{\theta p}{p^*}} \|\varphi_1\|_{p^*}^{p\theta}.
\]
Consequently, using the definition of $S$, we deduce that
\[
\lambda_1 = \frac{\|\varphi_1\|_{X_0}^p}{\|\varphi_1\|_{p\theta}^{p\theta}}
> \frac{S}{|\Omega|^{1 - \frac{\theta p}{p^*}}}.
\]

\begin{lem}
 for any $w \in L^{\theta p}(\Omega)$, the problem
\begin{equation}
\label{eq:aux}
\left\{
\begin{aligned}
\|u\|^{(\theta-1)p} (\fp u+\fps u) &= \lambda |w|^{\theta p - 2} w \quad &&\text{in } \Omega, \\
u &= 0 \quad &&\text{on } \partial \Omega,
\end{aligned}
\right.
\end{equation}
admits a unique weak solution $u \in X_0(\Omega)$. Moreover, the map $H : L^{\theta p}(\Omega) \to X_0(\Omega), \; w \mapsto u,$ 
is continuous.
\end{lem}
\begin{proof}
   The existence result follows by a classical minimization argument, and uniqueness is ensured by (A$_5^*$). Let $w_n \to w$ in $L^{\theta p}(\Omega)$ and set $u_n = H(w_n)$. Then taking $u_n$ as a test function we get 
   \begin{equation}
       \|u_n\|^{p\theta}=\int_\Omega |w_n|^{\theta p - 2} w_n u_n \, dx.
   \end{equation} 
   
By Hölder's inequality,
\[
\|u_n\|^{\theta p} \le \left( \int_\Omega |w_n|^{\theta p} \, dx \right)^{\frac{\theta p - 1}{\theta p}}
\left( \int_\Omega |u_n|^{\theta p} \, dx \right)^{\frac{1}{\theta p}}.
\]
Using the continuous embedding, it follows that $\{u_n\}_n$ is bounded in $W_0^{1,p}(\Omega)$. Hence, up to a subsequence, $u_n \rightharpoonup u$ in $X_0(\Omega)$ and $u_n \to u$ in $L^s(\Omega)$ for any $s \in (p, p^*)$
and $u_n(x) \to u(x)$ a.e. in $\Omega.$ Arguing as in Lemma \ref{lem:psbdd}, we deduce that $u$ is a weak solution of \eqref{eq:aux}, and hence $u = H(w)$. Testing with $u_n - u$, we obtain
\[
\mathfrak{A}_{p}(u_n,u_n - u) +\mathcal{A}_p(u_n,u_n-u,\RR^{2N}) = \int_\Omega |w_n|^{\theta p - 2} w_n (u_n - u)\, dx \to 0.
\]
Therefore, by property $(A_4^*)$, it follows that $u_n \to u$ strongly in $X_0(\Omega)$.
\end{proof}
\begin{lem}\label{lem:indexkset}
If $\lambda_k < \lambda_{k+1}$, then there exists a symmetric and compact set $A_0 \subset\widetilde{\Phi}^{\lambda_k}$ such that $i(A_0) = k.$
\end{lem}
\begin{proof}
Define the radial projection $\pi_{\theta p}(u)= u \|u\|_{p\theta}^{-1},$ for $u\in X_0(\Omega)\setminus\{0\},$
onto $\mathcal{N}_{\theta p} := \left\{ u \in X_0(\Omega) : \|u\|_{p\theta}^{p\theta} = 1 \right\}.$
Set $A := \pi_{\theta p}(\Phi^{\lambda_k}) = \left\{ w \in \mathcal{N}_{\theta p} : \|w\|^{\theta p} \le \lambda_k \right\}.$
Then, by Proposition \ref{prop:abstract} and Lemma \ref{lem:ev}, it follows that $i(A) = i(\Phi^{\lambda_k}) = k.$ Let $u = H(v)$ with $v \in A$. Then
\begin{equation}
    \|u\|^{\theta p}=\int_\Omega |v|^{\theta p - 2} v u \leq \left( \int_\Omega |v|^{\theta p} \, dx \right)^{\frac{\theta p - 1}{\theta p}}
\left( \int_\Omega |u|^{\theta p} \, dx \right)^{\frac{1}{\theta p}}
= \left( \int_\Omega |u|^{\theta p} \, dx \right)^{\frac{1}{\theta p}}.
\end{equation}
On the other hand,
\[
1 = \|u\|^{p\theta} (\mathfrak{A}_p(u,v) + \mathcal{A}_p(u,v,\RR^{2N})) 
\le \|u\|^{\theta p - 1} \|v\|.
\]
Thus, $\|u\|^{\theta p} \|u\|_{p\theta}^{-p\theta} \le 1 \le \|u\|^{\theta p - 1} \|v\|,$
which implies $\|u\|\|u\|_{p\theta}^{-1}\leq \|v\| ,$
Hence, $\|\pi_{\theta p}(u)\| \le \|v\|,$
and therefore $\pi_{\theta p}(u) \in A$. Define $\bar{J} := \pi_{\theta p} \circ J$. Then $\bar{J}(A) \subset A$. By the compact embedding $X_0(\Omega) \hookrightarrow L^{\theta p}(\Omega)$ and the continuity of $\bar{J}$, it follows that $\bar{A} := \bar{J}(A)$ is compact and $i(\bar{A}) = i(A) = k.$
Finally, define $\pi(u) := \frac{u}{\|u\|},$ for $u\in X_0(\Omega)\setminus\{0\}.$ Let $A_0 := \pi(\bar{A})$. Then $A_0 \subset \Phi^{\lambda_k}$ is compact and $i(A_0) = i(\bar{A}) = k.$   
\end{proof}
We now prove the multiplicity result.

\begin{proof}[Proof of the Theorem \ref{thm:mullinear}]	
We prove only $(ii)$, since (i) follows from a similar argument. By Lemma \ref{lem:psbdd}, the functional $I_\lambda$ satisfies the $(PS)_c$ condition for any $c < S^{\frac{\theta}{1 - \frac{\theta p}{p^*}}},$
so Proposition~\ref{prop:abst} applies with $b = S^{\frac{\theta}{1 - \frac{\theta p}{p^*}}}$. By Lemma \ref{lem:indexkset}, $\widetilde{\Phi}^{\lambda_{k+m}}$ contains a compact symmetric set $A_0$ with $i(A_0)=k+m$. Let $B_0=\widetilde{\Phi}^{\lambda_{k+1}}$, so that $i(S_1\setminus B_0)=k$. Let $R>r>0$ and define $A,B,X$ as in Proposition~\ref{prop:abst}. For $u \in B_0$, using Sobolev and Hölder inequalities, we obtain
\[
I_\lambda(ru) \ge \frac{r^{\theta p}}{\theta p} \|u\|^{\theta p} \left(1 - \frac{\lambda}{\lambda_{k+1}}\right)
- \frac{r^{p^*}}{p^*} S^{-\frac{p^*}{p}} \|u\|^{p^*}.
\]
Using $\lambda < \lambda_{k+1}$ and $\theta p < p^*$, we get that $\inf I(B) > 0$ for $r$ sufficiently small. For $u \in A_0 \subset \Phi^{\lambda_{k+m}}$, we have
\[
I(Ru) \le \frac{R^{\theta p}}{\theta p} \|u\|^{\theta p} \left(1 - \frac{\lambda}{\lambda_{k+m}}\right)
- \frac{R^{p^*}}{p^*} (\lambda_{k+m}|\Omega|^{1-p/p^*})^{-\frac{p^*}{p}} \|u\|^{p^*}\]
and hence $I_\lambda \le 0$ on $A$ for $R>r$ sufficiently large. Finally, for $u \in X$, we estimate
\[
I(u) \le \frac{\lambda_{k+m}-\lambda}{\theta p} \|u\|_{p\theta}^{p\theta}
- \frac{1}{p^*} \|u\|_{p\theta}^{p^*} (|\Omega|^{1-\frac{p^*}{\theta p}})^{-1}.
\]
Define
\[
g(t) = \frac{1}{\theta p}(\lambda_{k+m} - \lambda)t - \frac{1}{p^*}
\frac{t^{\frac{p^*}{\theta p}}}{|\Omega|^{1 - \frac{\theta p}{p^*}}}.
\]
Then $g$ attains its maximum at $t = (\lambda_{k+m} - \lambda)^{\frac{\theta p}{p^* - \theta p}} |\Omega|,$
and 
\begin{equation*}
    \sup g(t) = \left( \frac{1}{\theta p} - \frac{1}{p^*} \right)
(\lambda_{k+m} - \lambda)^{\frac{p^*}{p^* - \theta p}} |\Omega|.
\end{equation*}
Consequently,
\[
\sup I(X) \le \left( \frac{1}{\theta p} - \frac{1}{p^*} \right)
(\lambda_{k+m} - \lambda)^{\frac{p^*}{p^* - \theta p}} |\Omega|
\le \left( \frac{1}{\theta p} - \frac{1}{p^*} \right)
S^{\frac{\theta}{1 - \frac{\theta p}{p^*}}},
\]
since $\lambda_{k+m} - \lambda^{**} < \lambda$. By Proposition~\ref{prop:abst}, there exist $m$ distinct pairs of nontrivial critical points $\pm u_{j,\lambda}$, $j=1,\dots,m$, such that
\[
0 < I_\lambda(u_{j,\lambda}) \le \left( \frac{1}{\theta p} - \frac{1}{p^*} \right)
(\lambda_{k+m} - \lambda)^{\frac{p^*}{p^* - \theta p}} |\Omega|
\to 0 \quad \text{as } \lambda \nearrow \lambda_{k+1}.
\]
Moreover, $\left( \frac{1}{\theta p} - \frac{1}{p^*} \right) \|u_{j,\lambda}\|_{p^*}^{p^*}
= I_\lambda(u_{j,\lambda}) - \frac{1}{\theta p} \langle I_\lambda'(u_{j,\lambda}), u_{j,\lambda} \rangle
= I_\lambda(u_{j,\lambda}) \to 0,$
which implies $\|u_{j,\lambda}\|_{p\theta}\to 0$ by Hölder's inequality. Finally,  
\[
\|u_{j,\lambda}\|^{\theta p}
= \theta p\, I_\lambda(u_{j,\lambda}) + \lambda \|u_{j,\lambda}\|_{\theta p}^{\theta p}
+ \frac{\theta p}{p^*} \|u_{j,\lambda}\|_{p^*}^{p^*} \to 0.
\]
Thus, the proof is complete.
\end{proof}

\begin{rem}
    Owing to the homogeneity of the operator $\|\nabla u\|_{p}^{(\theta-1)p} \big(-\Delta_p u + (-\Delta)_p^s u\big),$ in Theorem \ref{thm:mullinear}, for any $b > 0$ we can obtain multiplicity results for a different range of the parameter $\lambda$.  Indeed, if $u$ is a solution of \eqref{p} corresponding to $M(t)=t^{\theta-1}$, then a straightforward computation shows that $\widetilde{u} := b^{\frac{p-1}{p^* - p(\theta-1) - 1}}\, u$
is a solution of $(P_\mu)$, where $\mu = \lambda\, b^{\frac{(p-1)(p^* - p\theta)}{p^* - p(\theta-1) - 1}}.$
\end{rem}

	\section{Existence result for the superlinear case}\label{sec:superlinear1}
Here, we consider \eqref{m} and $1<p<q<p^*$, without further mentioning. We recall the definitions of $m_{N,p,s}$ and $\beta_{N,p,q}$ given in \eqref{eq:params}. Using the classical mountain pass theorem, we study the solvability of \eqref{p}. 
To apply the classical mountain pass theorem, we need to have a suitable control from above for the function $I_\lambda$. For it a natural choice is to consider the following Talenti-type truncation function as defined in Theorem \ref{thm:talenti-estimates}.
In this framework, we have following control on $I_\lambda$.
	\begin{lem} \label{suplevel}Let $v_\varepsilon$ be defined as in Theorem \ref{thm:talenti-estimates}. Then, we have
				\begin{enumerate}\itemsep=2pt
			\item[(i)] if $1<p<q<p\theta<p^*$, $m_{N,p,s}>\beta_{N,p,q}$, $p\theta<q\frac{m_{N,p,s}}{\beta_{N,p,q}}$ and $b>0$ is sufficiently small, then there exists $\Lambda>0$ such that $\sup_{t\geq 0}I_\lambda(tv_\varepsilon)<c_\lambda,$ for any $\lambda \in (0,\Lambda)$ where $c_\lambda$ is given in Lemma \ref{sublinearcompactness}-$(i)$;
			\item[(ii)] if $1<p<q<p\theta<p^*$, $m_{N,p,s}>\beta_{N,p,q}$, $p\theta\geq q\frac{m_{N,p,s}}{\beta_{N,p,q}}$ and $b>0$ is sufficiently small, then we get $\sup_{t\geq 0}I_\lambda(tv_\varepsilon)<\widetilde{c},$ for any $\lambda>0$
	where $\widetilde{c}$ is given in Lemma \ref{weakcompact};			
		\item[(iii)] if $1<p<p\theta\leq q<p^*$, $m_{N,p,s}>\beta_{N,p,q}$  and $b>0$ is sufficiently small, then we get $\sup_{t\geq 0}I_\lambda(tv_\varepsilon)<\widetilde{c},$ for any $\lambda>0$
	where $\widetilde{c}$ is given in Lemma \ref{weakcompact};
		\item [(iv)] if $1<p<q< p\theta<p^*$ and $m_{N,p,s}\leq\beta_{N,p,q}$, then there exists $\lambda_*>0$ such that $\sup_{t\geq 0}I_\lambda(tv_\varepsilon)<\widetilde{c}$ for any $\lambda\geq \lambda_*$
	where $\widetilde{c}$ is given in Lemma \ref{weakcompact};
	  \item [(v)] if $1<p<p\theta\leq q<p^*$ and $m_{N,p,s}\leq\beta_{N,p,q}$, then there exists $\lambda_{**}>0$ such that $\sup_{t\geq 0}I_\lambda(tv_\varepsilon)<\overline{c},$ for any $\lambda\geq \lambda_{**}$
	where $\overline{c}$ is given in Lemma \ref{sublinearcompactness}-$(ii)$.
		\end{enumerate}					
	\end{lem}
	\begin{proof} 
	Let $\varepsilon>0$ and $\lambda>0$, we have
$$
I_\lambda(tv_\varepsilon)=a\frac{t^p}{p}\|v_\varepsilon\|^p+b\frac{t^{p\theta}}{p\theta}\|v_\varepsilon\|^{p\theta}-\lambda\frac{t^q}{q}\|v_\varepsilon\|^q_q-\frac{t^{p^*}}{p^*}\|v_\varepsilon\|_{p^*}^{p^*},
$$
from which we distinguish five cases.
	
	\vspace{0.1cm}
		\textbf{Case $(i)$.}  Here, let us consider $\lambda\in(0,\lambda_0)$ so small that $c_\lambda$ given in Lemma \ref{sublinearcompactness} satisfies $c_\lambda>0$.
		Using Theorem \ref{thm:talenti-estimates}, we deduce that
		\begin{equation}\label{1}
		\begin{aligned}
		I_\lambda(tv_\varepsilon)\leq \frac{t^p}{p}(aS+C\varepsilon^{m_{N,p,s}})+b\frac{t^{p\theta}}{p\theta}\|v_\varepsilon\|^{p\theta}-C\lambda\frac{t^q}{q}\varepsilon^{\beta_{N,p,q}}-\frac{t^{p^*}}{p^*}.
		\end{aligned}
		\end{equation}
		Let us denote
		\[f_{\varepsilon,\lambda}(t):=\frac{t^p}{p}(aS+C\varepsilon^{m_{N,p,s}})+b\frac{t^{p\theta}}{p\theta}\|v_\varepsilon\|^{p\theta}-C\lambda\frac{t^q}{q}\varepsilon^{\beta_{N,p,q}}-\frac{t^{p^*}}{p^*},\] 
		then, one can observe that $f_{\varepsilon,\lambda}(0)=0$ and $f_{\varepsilon,\lambda}(t)\to -\infty$ as $t\to\infty$. Thus, there exists $t_{\varepsilon,\lambda}\geq 0$ such that $\sup_{t\geq 0}f_{\varepsilon,\lambda}(t)=f_{\varepsilon,\lambda}(t_{\varepsilon,\lambda})$. If $t_{\varepsilon,\lambda}=0$, then we need nothing to prove, since $c_\lambda>0$. Suppose  $t_{\varepsilon,\lambda}>0$, we get $f'_{\varepsilon,\lambda}(t_{\varepsilon,\lambda})=0$, that is
		\begin{equation}\label{eqn}
			{t^{p-1}_{\lambda,\varepsilon}}(aS+C\varepsilon^{m_{N,p,s}})+b{t^{p\theta-1}_{\lambda,\varepsilon}}\|v_\varepsilon\|^{p\theta}-C\lambda{t^{q-1}_{\lambda,\varepsilon}}\varepsilon^{\beta_{N,p,q}}-{t^{p^*-1}_{\lambda,\varepsilon}}=0,
		\end{equation}
		from here, we get
		\[{t^{p-1}_{\lambda,\varepsilon}}aS<C\lambda{t^{q-1}_{\lambda,\varepsilon}}\varepsilon^{\beta_{N,p,q}}+{t^{p^*-1}_{\lambda,\varepsilon}},\]
		and considering $\lambda<\lambda_0$, we have
		\[aS<C\lambda_0{t^{q-p}_{\lambda,\varepsilon}}\varepsilon^{\beta_{N,p,q}}+{t^{p^*-p}_{\lambda,\varepsilon}}.\]
		Thus for sufficiently small $\varepsilon>0$, we can conclude that there exists a constant $\nu>0$, independent by $\varepsilon$ and $\lambda$, such that 
		\begin{equation}\label{nu1}
		t_{\lambda,\varepsilon}\geq\nu>0.
		\end{equation}
		Also, we have 
		$$
		{t^{p-1}_{\lambda,\varepsilon}}(aS+C\varepsilon^{m_{N,p,s}})+b{t^{p\theta-1}_{\lambda,\varepsilon}}\|v_\varepsilon\|^{p\theta}>{t^{p^*-1}_{\lambda,\varepsilon}},
		$$
		which implies that $t_{\lambda,\varepsilon}$ is bounded from above. Thus, choosing $b=\varepsilon^r$, where $r>{m_{N,p,s}}$, we obtain
		\begin{equation}\label{eqn1}
			f_{\lambda,\varepsilon}(t_{\lambda,\varepsilon})\leq \frac{t_{\lambda,\varepsilon}^p}{p}(aS+C_1\varepsilon^{m_{N,p,s}})-\frac{t_{\lambda,\varepsilon}^{p^*}}{p^*}-C{\lambda\frac{t_{\lambda,\varepsilon}^q}{q}}\varepsilon^{\beta_{N,p,q}}.
		\end{equation}
		Now, if we consider the function
		$$
		g(t):=\frac{t^p}{p}(aS+C_1\varepsilon^{m_{N,p,s}})-\frac{t^{p^*}}{p^*},
		$$
		which attains a maximum at point
		$$
		t^*:=\left(aS+C_1\varepsilon^{m_{N,p,s}}\right)^{\frac{1}{p^*-p}},
		$$
		with
		$$
		g(t^*)=\left(\frac{1}{p}-\frac{1}{p^*}\right)\left(aS+C_1\varepsilon^{m_{N,p,s}}\right)^\frac{N}{p},
		$$
		so that by \eqref{eqn1} and \eqref{nu1}, we obtain
		\begin{equation}\label{2}
		\begin{aligned}
			f_{\lambda,\varepsilon}(t_{\lambda,\varepsilon})&<\left(\frac{1}{p}-\frac{1}{p^*}\right)
			\left(aS+C_1\varepsilon^{m_{N,p,s}}\right)^\frac{N}{p}-C{\lambda\frac{{t^q_{\lambda,\varepsilon}}}{q}}\varepsilon^{\beta_{N,p,q}}\\
			&\leq \left(\frac{1}{p}-\frac{1}{p^*}\right)(aS)^\frac{N}{p}+C_1\varepsilon^{m_{N,p,s}}-\lambda{C_2}\varepsilon^{\beta_{N,p,q}},
		\end{aligned}
		\end{equation}
		for $\varepsilon>0$ sufficiently small, where $C_1$, $C_2>0$ are positive constants, independent by $\varepsilon$, $\lambda$.
		Now, in order to conclude the proof we need to verify that
		$$
		\left(\frac{1}{p}-\frac{1}{p^*}\right)(aS)^\frac{N}{p}+C_1\varepsilon^{m_{N,p,s}}-\lambda{C_2}\varepsilon^{\beta_{N,p,q}}<c_\lambda,
		$$
		for $\varepsilon>0$ sufficiently small. For this, we claim that
		\begin{equation}\label{afferma}
		C_1\varepsilon^{m_{N,p,s}}-\lambda{C_2}\varepsilon^{\beta_{N,p,q}}+\lambda^{\frac{p\theta}{p\theta-q}}C_3<0,
		\end{equation}
		still for $\varepsilon>0$ sufficiently small, with for simplicity
		$$
		C_3:=\left(\frac{p\theta-q}{p^*pq\theta}\right)\frac{\left((p^*-p)|\Omega|^\frac{p^*-q}{p^*}S^{-q/p}\right)^\frac{p\theta}{p\theta-q}}{\left(b(p^*-p\theta)\right)^\frac{q}{p\theta-q}}.
		$$
		If we consider the function
		$$
		h(\varepsilon):=C_1 \varepsilon^{m_{N,p,s}}-\lambda{C_2} \varepsilon^{\beta_{N,p,q}}+\lambda^{\frac{p\theta}{p\theta-q}}C_3,
		$$
		since  $m_{N,p,s}> \beta_{N,p,q}$, we get a minimum point for $h$ at
		$$
		\varepsilon_\lambda:=\left(\lambda\frac{C_2\,m_{N,p,s}}{C_1\,\beta_{N,p,q}}\right)^{\frac{1}{m_{N,p,s}-\beta_{N,p,q}}},
		$$
		with
		$$
		h(\varepsilon_\lambda)=-\lambda^{\frac{m_{N,p,s}}{m_{N,p,s}-\beta_{N,p,q}}}C_4
		+\lambda^{\frac{p\theta}{p\theta-q}}C_3,
		$$
		where for simplicity
		$$
		C_4:=\frac{(C_2)^{\frac{m_{N,p,s}}{m_{N,p,s}-\beta_{N,p,q}}}}{(C_1)^{\frac{\beta_{N,p,q}}{m_{N,p,s}-\beta_{N,p,q}}}}
		\left[\left(\frac{\beta_{N,p,q}}{m_{N,p,s}}\right)^{\frac{\beta_{N,p,q}}{m_{N,p,s}-\beta_{N,p,q}}}
		-\left(\frac{\beta_{N,p,q}}{m_{N,p,s}}\right)^{\frac{m_{N,p,s}}{m_{N,p,s}-\beta_{N,p,q}}}\right]
		$$
		with $C_4>0$ being $m_{N,p,s}> \beta_{N,p,q}$. Since in this case we have $p\theta<q\frac{m_{N,p,s}}{\beta_{N,p,q}}$, which implies that
		$$
		\frac{m_{N,p,s}}{m_{N,p,s}-\beta_{N,p,q}}<\frac{p\theta}{p\theta-q},
		$$
		we can find $\lambda_1>0$ so small that $h(\varepsilon_\lambda)<0$ for any $\lambda\in(0,\lambda_1)$.
		Thus, choosing $\Lambda<\min\{\lambda_0,\lambda_1\}$ even smaller and taking $\varepsilon=\varepsilon_\lambda$, we have claim \eqref{afferma} holds true for any $\lambda\in (0,\Lambda)$. From \eqref{1}, \eqref{2} and \eqref{afferma} we obtain $I_\lambda(tv_\varepsilon)<c_\lambda$.

\vspace{0.1cm}
		\textbf{Cases $(ii)$ and $(iii)$.}  {Arguing as in Case $(i)$, but with $\lambda>0$ generic, by combining \eqref{1} and \eqref{2}, we get		
		$$I_\lambda(tv_\varepsilon)\leq\left(\frac{1}{p}-\frac{1}{p^*}\right)(aS)^\frac{N}{p}+C_1\varepsilon^{m_{N,p,s}}-\lambda C_2\varepsilon^{\beta_{N,p,q}},
		$$
		with this time $C_2$ possibly depending on $\lambda$. In any case, since $m_{N,p,s}>\beta_{N,p,q}$, considering $\varepsilon$ small enough we can conclude the proof.}

\vspace{0.1cm}
	  \textbf{Case $(iv)$.} Using the fact $I_\lambda(0)=0$, $I_\lambda(tv_\varepsilon)\to -\infty$ as $t\to \infty$, there exists $t_{\varepsilon,\lambda}>0$ such that $I_\lambda(t_{\varepsilon,\lambda}v_\varepsilon)=\sup_{t\geq 0}I_\lambda(tv_\varepsilon)$ and, consequently, we could have $I_\lambda'(t_{\varepsilon,\lambda}v_\varepsilon)v_\varepsilon=0$. Thus,
		\begin{equation}\label{bounded}
		at^{p-1}_{\lambda,\varepsilon}\|v_\varepsilon\|^p+bt^{p\theta-1}_{\lambda,\varepsilon}\|v_\varepsilon\|^{p\theta}-\lambda t^{q-1}_{\lambda,\varepsilon}\|v_\varepsilon\|^{q}_q-t^{p^*-1}_{\lambda,\varepsilon}\|v_\varepsilon\|^{p^*}_{p^*}=0.
		\end{equation} 
		Since $1<p<\max\{p\theta,q\}<p^*$ from \eqref{bounded}, we have a bounded sequence $\{t_{\varepsilon,\lambda}\}_\lambda\subset\mathbb{R}^+$.  Then from \eqref{bounded}, we can get $\lambda t^{q-1}_{\lambda,\varepsilon}\|v\varepsilon\|^q_q\to \infty$, as $\lambda\to \infty$, which implies $t_{\lambda,\varepsilon}\to 0$ as $\lambda\to \infty$. Therefore, from \eqref{eqn1}, we can conclude that 
		\begin{equation}\label{3}
		\sup_{t\geq 0}I_\lambda(tv_\varepsilon)=I_\lambda(t_{\varepsilon,\lambda}v_\varepsilon)\to 0,
		\end{equation}
		as $\lambda\to\infty$. In other words, we can say that there exists $\lambda_*:=\lambda_*(N,p,\varepsilon)>0$ such that 
		$$
		\sup_{t\geq 0}I_\lambda(tv_\varepsilon)\leq \left(\frac{1}{p}-\frac{1}{p^*}\right)(aS)^{N/p},\quad\mbox{for any }\lambda\geq \lambda_*.
		$$
		This completes the proof for the Case $(iii)$.

\vspace{0.1cm}
	  \textbf{Case $(v)$.} The proof is identical as Case $(iii)$. This time, from \eqref{3} we choose $\lambda_{**}:=\lambda_{**}(N,p,\varepsilon)>0$ such that 
		$$
		\sup_{t\geq 0}I_\lambda(tv_\varepsilon)\leq \left(\frac{1}{p\theta}-\frac{1}{p^*}\right)(aS)^{N/p},\quad\mbox{for any }\lambda\geq \lambda_{**}.
		$$ This completes the proof.
	\end{proof}
\begin{rem}\label{osservazione}
We point out here that the five cases occurring in Lemma \ref{suplevel} (and so the five situations in Theorem \ref{T1}) are mainly consequences of the dichotomy in Lemma \ref{sublinearcompactness}. Indeed, if $q<p\theta$ by Lemma \ref{sublinearcompactness}-$(i)$ we notice that $c_\lambda\to-\infty$ as $\lambda\to\infty$. Thus, we can not get a solution with positive energy functional if $\lambda$ is large. For this reason, in Lemma \ref{suplevel}-$(iv)$ we consider the threshold $\widetilde{c}$ of the weaker Palais Smale condition of Lemma \ref{weakcompact}. 

On the other hand, if $q<p\theta$ we can expect that $c_\lambda>0$ for $\lambda$ small. But in order to stay below this threshold $c_\lambda$ with the help of the Talenti function $v_\varepsilon$ of Theorem \ref{thm:talenti-estimates}, we need a new restriction $p\theta<q\frac{m_{N,p,s}}{\beta_{N,p,q}}$, as required in Lemma \ref{sublinearcompactness}-$(i)$. However, in the other situation of Lemma \ref{sublinearcompactness}-$(ii)$, the same approach can not work.

Finally, even if in Lemma \ref{suplevel}-$(iii)$ we have $q\geq p\theta$, we consider $\widetilde{c}$ of Lemma \ref{weakcompact} instead of $\overline{c}$ of Lemma \ref{sublinearcompactness}-$(ii)$. This is due to the fact that $\overline{c}<\widetilde{c}$ and the energy functional $I_\lambda(v_\varepsilon)$ needs to fall in the wider range.
\end{rem}
Next we will establish that the energy functional has mountain pass geometry.
	\begin{lem}\label{mpl}
		Let $\lambda>0$ and $\varepsilon>0$ as in above Lemma. Then, there exists $\rho,\alpha>0$ such that
		\begin{enumerate}
			\item [(i)] $I_\lambda(u)\geq \alpha$ for any $u\in X_0(\Omega)$ with $\|u\|=\rho$;
			\item [(ii)] there exists $t_\varepsilon>0$ sufficiently large such that $I_\lambda(tv_\varepsilon)<\alpha$ whenever $\|t_\varepsilon v_\varepsilon\|>\rho$, where $v_\varepsilon$ is defined in Theorem \eqref{thm:talenti-estimates}.
		\end{enumerate}
	\end{lem}
	\begin{proof} From embedding theorem and \eqref{bsc}, we have 
		\[I_\lambda(u)\geq \frac{a}{p}{\|u\|^p}-{\lambda}{C_q}\|u\|^q-S^\frac{p^*}{p}\|u\|^{p^*}.\] From 
		here, it is not difficult to observe that, as $q\in (p,p^*)$, we have 
		\[I_\lambda(tu)\to -\infty, \  t\to \infty\] for any fixed $u\in X_0(\Omega)$ with small norm and thus $(ii)$ holds true. It is also easy to verify $(i)$ for small $\rho$.
	\end{proof}
	
	\begin{proof}[Proof of the Theorem \ref{T1}]
	From Lemma \ref{mpl}, together with the mountain pass theorem without $(PS)$ condition, see \cite[Theorems 1.15 and 2.8]{mpt}, there exists a $(PS)_{m_\lambda}$ sequence $\{u_n\}_n\subset X_0(\Omega)$  of $I_\lambda$, at the positive critical mountain pass value given by
	\[m_\lambda=\inf_{\eta\in \Gamma}\max_{t\in [0,1]}I_\lambda(\eta(t)),\] where \[\Gamma:=\{\eta\in C([0,1];X_0(\Omega)):\,\,\eta(0)=0\mbox{ and } \eta(1)=tv_\varepsilon\}.\] 
	Clearly
	\[m_\lambda\leq \sup_{t\geq 0}I_\lambda(tv_\varepsilon),\] 
	so that we can apply Lemma \ref{suplevel}, combined with Lemma \ref{sublinearcompactness} for parts $(i)$ and $(v)$, and with Lemma \ref{weakcompact} for parts $(ii)$, $(iii)$ and $(iv)$, to guarantee the existence of a nontrivial weak solution of \eqref{p}. To end the proof, we note that $m_\lambda<\overline{c}$ for  $\lambda$ sufficiently large in the case $(v)$ (because $m_\lambda\to 0$ when $\lambda\to \infty$). Thus  $I_\lambda$ satisfy $(PS)_{m_\lambda}$ condition. Therefore, there exists  a sequence $\{u_n\}_n\subset X_0(\Omega)$ such that $I_\lambda(u_n)\to  m_\lambda$ and $I_\lambda'(u_n)\to 0$, and  up to a subsequence we would have $u_n\to u_\lambda$ in $X_0(\Omega)$. Passing the limit we have $I_\lambda(u_\lambda)=m_\lambda$ and $I_\lambda'(u_\lambda)=0$. Thus, we obtain
    \begin{align}\label{inq4}
       m_\lambda= I_\lambda(u_\lambda)&=  a\left(\frac{1}{p}-\frac{1}{q}\right)\|u_\lambda\|^p+b\left(\frac{1}{p\theta}-\frac{1}{q}\right)\|u_\lambda\|^{p\theta}-\left(\frac{1}{p^*}-\frac{1}{q}\right)\|u\|^{p^*}_{p^*}\\
       &\geq a\left(\frac{1}{p}-\frac{1}{q}\right)\|u_\lambda\|^p\nonumber.
    \end{align} Now, from \eqref{inq4}, we can conclude that $\|u_\lambda\|\to 0$, when $\lambda\to \infty$.
	\end{proof}
	
\section{Multiplicity result for the superlinear case}\label{sec:superlinear2}
Throughout this section, we assume \eqref{m} and $1<p<q<p^*$ without further mentioning. To obtain the multiplicity result, we employ the following version of the Symmetric Mountain Pass Theorem (see \cite{SMPT}).
\begin{theorem}\label{SMPT}
    Let \(E = V \oplus W\) be a real Banach space with
\(\dim V < \infty\). Suppose that
\(I \in C^{1}(E,\mathbb{R})\) is an even functional satisfying
\(I(0)=0\) and 

\begin{enumerate}\itemsep=2pt
    \item[$(I_1)$] There exist \(\rho,\alpha>0\) such that $ \inf_{u\in \partial B_{\rho}(0)\cap W} I(u)\ge \alpha.$

    \item[$(I_2)$] There exists a subspace \(\widetilde{V}\subset E\)
    such that $
    \dim V < \dim \widetilde{V}<\infty,
$
    and $   \max_{u\in \widetilde{V}} I(u)\le M$
    for some constant \(M>0\).

    \item[$(I_3)$] The functional \(I\) satisfies the \((PS)_c\)
    condition for any $  c\in (0,M),$
    where \(M\) is given in \textup{$(I_2)$}.
\end{enumerate}
Then \(I\) possesses at least
$\dim \widetilde{V}-\dim V$
pairs of nontrivial critical points.
\end{theorem}
To apply Theorem \ref{SMPT}, we first truncate the associated energy functional. Indeed, choose a number $
A\in\left(a,\frac{q}{p}a\right)
$. Since \(M\) is continuous, increasing, and \(M(0)>0\), there exists a unique \(s_0>0\) such that \(M(s_0)=A\). In particular, $s_0=\left(\frac{A-a}{b}\right)^{\frac{1}{\theta-1}}.$ 
We set
\[
M_A(s):=
\begin{cases}
M(s),
&  \ \textrm{if} \  0\le s\le s_0,\\[2mm]
M(s_0),
&  \ \textrm{if} \  s\ge s_0,
\end{cases}
\]
and we consider the following truncated problem 
\begin{equation}\label{MA}
\left\{
\begin{aligned}
M_A\bigl(\|u\|^p\bigr)(-\Delta_pu+(-\Delta_p)^su) &= \lambda |u|^{q-2}u+|u|^{p^*-2}u && \text{in } \Omega,\\
u &= 0 && \text{in } \mathbb{R}^{N}\setminus\Omega.
\end{aligned}
\right.
\end{equation} 
Define
\[
\widehat{M}_A(t):=\int_0^t M_A(s)\,ds.
\]
The  energy functional \(I_{A,\lambda}:X_0(\Omega)\to\mathbb{R}\)  associated with \eqref{MA} is given by
\[
I_{A,\lambda}(u)
=
\frac1p \widehat{M}_A\bigl(\|u\|^p\bigr)
-\frac{\lambda}{q}\|u\|_q^q
-\frac{1}{p^*}\|u\|_{p^*}^{p^*}
\]
We  say $u\in X_0(\Omega)$ is  weak solution of \eqref{MA}, if for any $\phi\in X_0(\Omega)$, we have
\[M_A(\|u\|^p)(\mathfrak{A}_p(u,\phi)+\mathcal{A}_{p}(u,\phi,\RR^{2N}))=\lambda\int_\Omega|u|^{q-2}u\phi dx+\int_\Omega|u|^{p^*-2}u\phi dx.\]
The advantage of the above truncation is that, by definition of \(M_A\), any weak solution \(u\in X_0(\Omega)\) of \eqref{MA} with \(\|u\|<s_0\) satisfies \(M_A(\|u\|^p)=M(\|u\|^p)\), and hence is also a weak solution of \eqref{p}. Therefore, it suffices to seek multiple critical points of \(I_{A,\lambda}\) with small norms.

\begin{lem}\label{tpsc}
   If $\{u_n\}_n\subset X_0(\Omega)$ is such that $I_{A,\lambda}(u_n)\to c $ and $I'_{A,\lambda}(u_n)\to 0$. Then $\{u_n\}_n$ is bounded in $X_0(\Omega)$.  
\end{lem}
\begin{proof}
    We have \begin{align}\label{mabdd}
        c+o_n(1)&=I_{A,\lambda}(u_n)-\frac{1}{q} I'_{A,\lambda}(u_n)u_n\nonumber\\
        &\geq \frac{a}{p}\|u_n\|^p-\frac{A}{q}\|u_n\|^p-\left(\frac{1}{p^*}-\frac{1}{q}\right)\|u_n\|^{p^*}_{p^*}\geq \left(\frac{a}{p}-\frac{A}{q}\right)\|u_n\|^p, 
    \end{align} 
    where we have used the fact $\widehat{M}_A(s)\geq as$ and $M_A(s)\leq A$ for any $s\in \mathbb{R}^+\cup \{0\}$. Using $A<\frac{q}{p}a$,  in \eqref{mabdd}, we can conclude the proof.
\end{proof}

\begin{lem}\label{lem:clevel}
    Define
    \[c^*=\min\left\{\left(\frac{1}{p}-\frac{1}{p^*}\right)(S/A)^{N/p}, \left(\frac{1}{q}-\frac{1}{p^*}\right)(aS)^\frac{N}{p} ,\left(\frac{a}{p}-\frac{A}{q}\right)s_0^{p} \right\}.\] Then  $I_{A,\lambda}$ satisfy $(PS)_c$ condition at any level $c<c^*$.
\end{lem}
\begin{proof} Let $\{u_n\}_n\subset X_0(\Omega)$ be such that $I_{A,\lambda}(u_n)\to c<c^*$ and $I'_{A,\lambda}(u_n)\to 0$.  If $\|u_n\|\geq s_0$, then $M_A(u_n)=A$. Following similar  arguments as in [\cite{jdemixed}, Lemma 2.4], we can show that 
$$c\geq\left(\frac{1}{p}-\frac{1}{p^*}\right)(S/A)^{N/p},$$
which contradicts  $c<c^*$ and hence $u_n\to u$ in $X_0(\Omega)$. Assuming $\|u_n\|\leq s_0$ and 
  proceeding as in the proof of Lemma \ref{sublinearcompactness}-$(ii)$, we obtain 
  \[c+o_n(1)=I_{A,\lambda}(u_n)-\frac{1}{q}I'_{A,\lambda}(u_n)\geq \left(\frac{1}{q}-\frac{1}{p^*}\right)(aS)^{N/p},\] which again gives a contradiction as $c<c^*$, and consequently $u_n\to u$ in $X_0(\Omega)$.
\end{proof}
In what follows, we show that the functional \(I_{A,\lambda}\) satisfies \((I_1)\) and \((I_2)\) of Theorem \ref{SMPT}.

\begin{lem}\label{lem:I1}
for any \(\lambda>0\), there exist \(\rho_\lambda,\alpha_\lambda>0\) such that $\inf_{u\in \partial B_{\rho_\lambda}(0)} I_{A,\lambda}(u)\ge \alpha_\lambda.$
\end{lem}
\begin{proof}
By Sobolev embedding, there exist constants \(d_1,d_2>0\), independent of \(\lambda\), such that
\[
I_{A,\lambda}(u)\ge a\|u\|^p - d_1\|u\|^q - d_2\|u\|^{p^*}.
\]
The conclusion follows from \(p<q<p^*\).
\end{proof}
\begin{prop}\label{prop:I3}
For any \(k\in\mathbb{N}\) and \(M^*>0\), there exists \(\lambda_k^*>0\) such that for any \(\lambda\ge \lambda_k^*\), one can find a \(k\)-dimensional subspace \(V_k^\lambda\subset X_0(\Omega)\) satisfying $\max_{u\in V_k^\lambda} I_{A,\lambda}(u) < M^*.$
\end{prop}
\begin{proof}
 Let $ \phi\in C_0^\infty(B_1(0)),
$  and choose $\{x_1,\dots,x_k\}\subset\Omega$ and $\delta>0$ such that, for any
$i,j\in I:=\{1,\dots,k\}$,
$
B_\delta(x_i)\subset\Omega,
\;
B_\delta(x_i)\cap B_\delta(x_j)=\varnothing
\;\text{if }i\neq j.
$
for any $i\in I$, define $\phi_i^\delta(x):=\phi\left(\frac{x-x_i}{\delta}\right).$ 
Then $\|\phi_i^\delta\|^p
=
\delta^{N-p}\|\phi\|^p,$ and $\|\phi_i^\delta\|_q^p
=
\delta^{\frac{Np}{q}}\|\phi\|_q^p,$
and therefore
\begin{equation}\label{eq:63}
    \begin{aligned}
        A_\delta
:=
\frac{\|\phi_i^\delta\|^p}{\|\phi_i^\delta\|_q^p}
=
\delta^{N-p-\frac{Np}{q}}
\frac{\|\phi\|^p}{\|\phi\|_q^p}.
    \end{aligned}
\end{equation}
As $\mathbb{R}^k$ is finite-dimensional, there exists a constant
$d_1=d_1(k,p,q)>0$, such that
\begin{equation}\label{eq:64}
    \begin{aligned}
        \left(
\sum_{i=1}^k |y_i|^q
\right)^{p/q}
\ge
d_1
\sum_{i=1}^k |y_i|^p,
\quad
\text{for any } (y_1,\dots,y_k)\in\mathbb{R}^k.
    \end{aligned}
\end{equation}
Set
$V_{k,\delta}
:=
\operatorname{span}\{\phi_1^\delta,\dots,\phi_k^\delta\}.$
Then, for any $u=\sum_{i=1}^k \alpha_i\phi_i^\delta\in V_{k,\delta}$ and using \eqref{eq:63}-\eqref{eq:64}, 
we have
\begin{align}\label{eqfini}
\|u\|_q^p
&=
\left(
\int_{B_{\delta}(x_1)\cup...\cup B_{\delta}(x_k)}
\left|
\sum_{i=1}^k \alpha_i\phi_i^\delta
\right|^q
dx
\right)^{p/q}=
\left(
\sum_{i=1}^k
\| \alpha_i \phi_i^\delta\|_q^q
\right)^{p/q}\\
&\ge
d_1
\sum_{i=1}^k \|\alpha_i \phi_i^\delta\|_q^p\nonumber=
d_1
\sum_{i=1}^k A_{\delta}^{-1} \|\alpha_i \phi_i^\delta\|^p\nonumber
=d_2
\delta^{-\left(N-p-\frac{Np}{q}\right)}
\|u\|^p \nonumber,
\end{align}
where
$d_2=d_1 \frac{\|\phi\|^p}{\|\phi\|_q^p}.$  The ineqaility \eqref{eqfini} provides
\begin{align*}
I_{A,\lambda}(u)
&\leq
\frac{a}{p}\|u\|^p
-\frac{\lambda}{q}\int_{\bigcup_{i=1}^k B_\delta(x_i)}|u|^q\,dx \leq
\frac{a}{p}\|u\|^p
-\lambda d_2d_3
\delta^{-\left(N-p-\frac{Np}{q}\right)\frac{q}{p}}
\|u\|^q.
\end{align*}
Thus, for suitable positive constants
$d_4=d_4(k,p,q)$, and setting
\[\gamma:=-\left(N-p-\frac{Np}{q}\right)\frac{q}{p}
=N-\frac{(N-p)q}{p}>0,\]
we infer that
\begin{equation}\label{vkd}
 I_{A,\lambda}(u)
\leq
\frac{a}{p}\|u\|^p
-\lambda d_4\delta^{-\gamma}\|u\|^q
,
\quad
\text{for any } u\in V_{k,\delta}.   
\end{equation}
Since $q<p^*$, we have $\gamma<N$. Hence, we can choose $
\gamma_0\in(\gamma,N)
$ and define
\[
h_\delta(t)
:=
\frac{a}{p}t^p
-d_4\delta^{-\gamma_0+\gamma}t^q,
\qquad t>0.
\]
The function $h_\delta$ attains its maximum at
$t_\delta=\left(\frac{a}{d_4q}
\right)^{\frac{1}{q-p}}
\delta^{\frac{\gamma_0-\gamma}{q-p}}.$
Since $\gamma_0\in(\gamma,N)$, it follows that
$h_\delta(t_\delta)\to0
\text{ as }\delta\to0^+.
$ Therefore, there exists
$\delta^*
=\delta^*(k,p,q,N,a)>0$,
such that \[
\max_{t\geq0}h_\delta(t)
\leq\frac{M^*}{p},
\quad \text{for any }\delta\in(0,\delta^*].
\]
Define \(\lambda_k^*:=(\delta^*)^{-\gamma_0}\). For any \(\lambda\ge \lambda_k^*\), set $V_k^\lambda := V_{k,\delta}, \;\delta=\lambda^{-1/\gamma_0}.$
Then \(\delta^{-\gamma_0}=\lambda\ge (\delta^*)^{-\gamma_0}\), which implies \(\delta\le \delta^*\). Consequently, for any \(u\in V_k^\lambda\), using \eqref{vkd}, we obtain
\begin{align*}
I_{A,\lambda}(u)
&\leq
\frac{a}{p}\|u\|^p
-\delta^{-\gamma_0}d_5\delta^\gamma\|u\|^q
=
\frac{a}{p}\|u\|^p
-d_4\delta^{-\gamma_0+\gamma}\|u\|^p \leq
\max_{t\geq0}h_\delta(t)
\leq
\frac{M^*}{p},
\end{align*} and this completes the proof.
\end{proof}

\begin{proof}[Proof of the Theorem \ref{MR}]	
Fix \(k\in\mathbb{N}\) and we aim to apply Theorem \ref{SMPT} with \(W=X_0(\Omega)\). Condition \((I_1)\) follows from Lemma \ref{lem:I1}. Let \(M^*<c^*\), where \(c^*\) is given in Proposition \ref{lem:clevel}; then \((I_3)\) holds by Lemma \ref{lem:clevel}. Moreover, \((I_2)\) is satisfied by the subspace \(V_k^\lambda\) from Proposition \ref{prop:I3}, provided \(\lambda\ge \lambda_k^*\).
\\
Since \(I_{A,\lambda}(0)=0\) and \(I_{A,\lambda}\) is even, Theorem \ref{SMPT} yields, for any \(\lambda\ge \lambda_k^*\), at least \(k\) pairs of nontrivial solutions of \eqref{MA}. Let \(u\in X_0(\Omega)\) be one such solution. As \(I_{A,\lambda}(u)\le M^*<c^*\), we obtain
\[
a\left(\frac{1}{p}-\frac{1}{q}\right)s_0^{p}
\ge c^* > I_{A,\lambda}(u)-\frac{1}{q}I_{A,\lambda}'(u)u
\ge a\Big(\frac{1}{p}-\frac{1}{q}\Big)\|u\|^p,
\]
which implies \(\|u\|<s_0\). Hence, by the definition of \(M_A\), we have \(M_A(\|u\|^p)=M(\|u\|^p)\), so \(u\) is a weak solution of \eqref{p}. This completes the proof. 
\end{proof}

\begin{rem}
     The proof shows that Theorem \ref{MR} remains valid for any general functions 
\( M(\cdot) \in C([0,\infty),(0,\infty)) \). Moreover, one can extend the proof to more general perturbative nonlinearities in place of \( |u|^{q-2}u \). In particular, if 
\( f(x,u) \in C(\Omega \times \mathbb{R}, \mathbb{R}) \) is odd in the second variable, has subcritical growth at infinity, satisfies an Ambrosetti--Rabinowitz type superlinearity, and is superlinear near the origin uniformly in \( x \in \Omega \), then the theorem would be valid in this setting by similar arguments.
    \end{rem} 

\section{Global minimizer and nonexistence result for the superlinear case}\label{sec:superlinear3}
In this section, we consider $1<p<q<p^*$ and ${m_{N,p,s}}>\beta_{N,p,q}$, throughout. 
We establish the existence of a global minimizer for \eqref{p} and prove that, 
for sufficiently small \( \lambda \), problem \eqref{p} admits only the trivial solution. For this, we consider two subsections.

\subsection{Global Minimizer}
For any \( u \in X_0(\Omega) \setminus \{0\} \) and \( \lambda \geq 0 \), we define the fiber map \( \phi_{\lambda,u} : [0,\infty) \to \mathbb{R} \) by $$\phi_{\lambda,u}(t) := I_\lambda(tu),$$
where $I_\lambda$ is defined in \eqref{eq:ilambda}.
\begin{lem}\label{lem:7.1}
We have the following assertions:
		\begin{enumerate}
			\item [(i)] If \eqref{s11} holds, then there exist \( \varepsilon_1 = \varepsilon_1(\lambda,u) > 0 \) and \( \varepsilon_2 = \varepsilon_2(\lambda,u) > 0 \) such that $\phi_{\lambda,u}(t) > 0$ for any $t \in (0,\varepsilon_1),$ and $\phi'_{\lambda,u}(t) > 0$ for any $t \in (0,\varepsilon_2).$
			\item [(ii)] If \eqref{s12} holds, then $\lim_{t \to \infty} \phi_{\lambda,u}(t) = \infty,$ $\lim_{t \to \infty} \phi'_{\lambda,u}(t) = \infty.$
\end{enumerate}
\end{lem}
\begin{proof}
   Writing
\[
\phi_{\lambda,u}(t)
= \frac{1}{p} \widehat{M}\big(t^p \|u\|^p\big)
- \frac{t^{p^*}}{p^*} \|u\|_{p^*}^{p^*}
- \lambda \frac{t^q}{q}\|u\|_q^{q}
\]
we estimate each term separately. If \eqref{s11} holds true, we have 
$$\lim_{t \to 0} \frac{\widehat{M}(t^p \|u\|^p)}{t^p \|u\|^p} > 0,$$
which yields the conclusion of $(i)$.

While, if \eqref{s12} holds, using the continuity of \( M \), there exist constants \( c_1, c_2 > 0 \) such that 
$$\widehat{M}(t) \geq c_1 t^{\frac{r}{p}} - c_2$$
for any  $t \geq 0.$ Thus we obtain, for suitable constants \( c_i > 0 \),
\[
\phi_{\lambda,u}(t)
\geq \frac{c_1}{p} t^r \|u\|^r
- \frac{t^{p^*}}{p^*} \|u\|_{p^*}^{p^*}
- c_3 t^q \|u\|_q^q
- c_2.
\]
Since \( r > p^* \), it follows that $\phi_{\lambda,u}(t) \to \infty$ as $ t \to \infty,$
which proves the second assertion in $(ii)$.
\end{proof}

For any \( u \in X_0(\Omega) \setminus \{0\} \), let us consider the following system
\begin{equation}\label{18}
    \left\{
    \begin{aligned}
        &\phi_{\lambda,u}(t) = 0,\\
&\phi'_{\lambda,u}(t) = 0,\\
&\phi_{\lambda,u}(t) = \displaystyle \inf_{s>0} \phi_{\lambda,u}(s).
    \end{aligned}
    \right.
\end{equation} 
Thus, we get the resolution for \eqref{18}.

\begin{lem}\label{lem:7.3}
Let \eqref{s1}, \eqref{s11} and \eqref{s12} hold true.
Then, for any \( u \in X_0(\Omega) \setminus \{0\} \), system \eqref{18} admits a solution \( (\lambda_0(u), t_0(u)) \), which is uniquely determined with respect to \( \lambda \).
\end{lem}
\begin{proof}
    We first show that, for any \( u \in X_0(\Omega) \setminus \{0\} \), the set
\[
\Lambda_u := \left\{ \lambda \geq 0 : \inf_{t \geq 0} \phi_{\lambda,u}(t) \geq 0 \right\}
\]
is nonempty. Fix \( \bar{\lambda} > 0 \). By Lemma~\ref{lem:7.1}, there exist \( \varepsilon_1, \delta_1 > 0 \) such that $\phi_{\bar{\lambda},u}(t) > 0$ for any $t \in (0,\varepsilon_1) \cup (\delta_1,\infty).$
For any \( \lambda \leq \bar{\lambda} \), since \( \phi_{\lambda,u}(t) \geq \phi_{\bar{\lambda},u}(t) \), it follows that \( \phi_{\lambda,u} \) is positive on \( (0,\varepsilon_1) \cup (\delta_1,\infty) \).

Let \( \{\lambda_n\}_n \) be a decreasing sequence converging to zero. Then \( \phi_{\lambda_n,u} \to \phi_{0,u} \) uniformly on the compact interval \( [\varepsilon_1,\delta_1] \). By \eqref{s1} and the fact that the constant \( S \) in \eqref{bsc} is not attained, we have $\inf_{[\varepsilon_1,\delta_1]} \phi_{0,u} > 0.$
Hence, there exists \( k_0 \) such that \( \phi_{\lambda_k,u} > 0 \) on \( [\varepsilon_1,\delta_1] \) for any \( k \geq k_0 \). For \( k \) sufficiently large so that \( \lambda_k < \bar{\lambda} \), we obtain \( \lambda_k \in \Lambda_u \), and thus \( \Lambda_u \neq \emptyset \). Moreover, \( \Lambda_u \) is bounded from above. Indeed, for any fixed \( t_0 > 0 \), $\phi_{\lambda,u}(t_0) \to -\infty$ as $\lambda \to \infty.$
We define
\[
\lambda_0(u) := \sup \Lambda_u.
\]
for any \( \varepsilon_0> \varepsilon > 0 \), for a fixed $\varepsilon_0>0,$ we denote \( t_0(\varepsilon) \) as the first critical point of \( \phi_{\lambda_0(u)+\varepsilon,u} \) such that $\phi_{\lambda_0(u)+\varepsilon,u}(t_0(\varepsilon)) < 0.$ Since the map \( \varepsilon \mapsto \phi_{\lambda_0(u)+\varepsilon,u}(t) \) is decreasing, the function \( \varepsilon \mapsto t_0(\varepsilon) \) is bounded from below. Define
\[
t_0(u) := \liminf_{\varepsilon \to 0} t_0(\varepsilon).
\]
Passing to the limit inferior, we obtain $\phi_{\lambda_0(u),u}(t_0(u)) \leq 0.$ On the other hand, since \( \lambda_0(u) \in \Lambda_u \), it follows that \( \phi_{\lambda_0(u),u}(t) \geq 0 \) for any \( t > 0 \), and in particular at \( t = t_0(u) \). Therefore, $\phi_{\lambda_0(u),u}(t_0(u)) = 0.$ Thus , $(\lambda_0(u),t_0(u))$ solves \eqref{18}.
\\
Finally, we prove uniqueness. Suppose that \( (\lambda_0(u),t_0(u)) \) and \( (\widetilde{\lambda}_0(u),\widetilde{t}_0(u)) \) are two solutions of system \eqref{18}. We claim that $\lambda_0(u) = \widetilde{\lambda}_0(u)$. If not, we may assume without loss of generality that \( \lambda_0(u) > \widetilde{\lambda}_0(u) \). Recall that for any fixed $t > 0$ and $u \neq 0$, the map $\lambda \mapsto \phi_{\lambda,u}(t)$ is strictly decreasing because the coefficient of $\lambda$ is strictly negative. Evaluating both fiber maps at the point $\widetilde{t}_0(u)$, we obtain:
\[
\phi_{\lambda_0(u),u}(\widetilde{t}_0(u)) < \phi_{\widetilde{\lambda}_0(u),u}(\widetilde{t}_0(u)).
\]
Since $(\widetilde{\lambda}_0(u),\widetilde{t}_0(u))$ is a solution to \eqref{18}, we know $\phi_{\widetilde{\lambda}_0(u),u}(\widetilde{t}_0(u)) = 0$. Thus, $\phi_{\lambda_0(u),u}(\widetilde{t}_0(u)) < 0$. However, since $(\lambda_0(u),t_0(u))$ also solves \eqref{18}, its global infimum must be exactly zero, which implies $\phi_{\lambda_0(u),u}(t) \geq 0$ for any $t > 0$. Evaluating this at $t = \widetilde{t}_0(u)$ yields $0 \leq \phi_{\lambda_0(u),u}(\widetilde{t}_0(u)) < 0$, which is a contradiction. Therefore, \( \lambda_0(u) = \widetilde{\lambda}_0(u) \). This completes the proof.
\end{proof}

\begin{cor}\label{cor:7.4}
Let \eqref{s1}, \eqref{s11} and \eqref{s12} hold true.
Then, for any $n\geq 1$ and any $u\in X_0(\Omega)\setminus\{0\},$ we have$\lambda_{0}(n u)=\lambda_0(u).$
\end{cor}
\begin{proof}
Combining Lemma \ref{lem:7.3} with the uniqueness of solutions to the corresponding ODE system, we can easily conclude the proof.
\end{proof}
Let us set
\begin{equation}
    \lambda_0^*=\inf_{u\in X_0(\Omega)\setminus\{0\}} \lambda_0(u).
\end{equation}
The following two lemmas establish necessary conditions ensuring that the parameter $\lambda_0^*$ possesses a nontrivial range.
\begin{lem}\label{lem:7.4}
Let \eqref{s15} hold and let us assume
$$\inf_{t>0}t^{-\frac{p^*}{p}}\widehat{M}(t)=S^{-\frac{p^*}{p}} p/p^*.$$
Then, there exists a function $v\in X_0(\Omega)$ such that $\lambda_0(v)<\lambda$ for any arbitary $\lambda\geq0.$
\end{lem}
\begin{proof}
Without loss of generality, we may assume that $0 \in \Omega$. Let $r>0$ be such that $B_{2r}(0)\subset \Omega$. Let take $v_\varepsilon$ is defined as Theorem \ref{thm:talenti-estimates}.
Let \( t_0 > 0 \) be such that
\[
\inf_{t>0} t^{-p^*/p}\widehat{M}(t)
= (t_0^pS)^{-p^*/p}\widehat{M}(t_0^pS)=S^{-\frac{p^*}{p}}\frac{p}{p^*}, \text{ i.e. } \frac{\widehat{M}(t_0^pS)}{p}=\frac{t_0^{p^*}}{p^*}.
\]
Then 
\begin{equation}\label{eq:phiii}
    \begin{aligned}
        \phi_{\lambda,v_\varepsilon}(t_0) =\frac{1}{p}\widehat{M}(t_0^p\|v_\varepsilon\|^p)-\frac{\lambda t_0^q}{q}\|v_\varepsilon\|^q_q-\frac{t_0^{p^*}}{p^*}.
    \end{aligned}
\end{equation}
By the definition of \(m_{N,p,s}\) and using \eqref{eq:est} and \eqref{s15}, we can infer that
\begin{equation*}
    \begin{aligned}
         \frac{1}{p}\widehat{M}(t_0^p\|v_\varepsilon\|^p)&=  \frac{1}{p}\widehat{M}(t_0^p(S+O(\varepsilon^{\frac{N-p}{p-1}})+O(\varepsilon^{m_{N,p,s}}))
         \\
         &\leq \frac{1}{p}\widehat{M}(t_0^p S) + \frac{1}{p}\widehat{M}(t_0^p O(\varepsilon^{\frac{N-p}{p-1}})) + \frac{1}{p}\widehat{M}(t_0^p O(\varepsilon^{m_{N,p,s}})) + O(\varepsilon^{m_{N,p,s}}).
    \end{aligned}
\end{equation*}
Observe that $\widehat{M}(t)\leq t \|M\|_{L^\infty(0,t)}$ using the continuity of $M(\cdot)$ in $\RR_+.$ Thus we get that
\begin{equation*}
    \begin{aligned}
         \frac{1}{p}\widehat{M}(t_0^p\|v_\varepsilon\|^p)\leq \frac{1}{p}\widehat{M}(t_0^p S) + O(\varepsilon^{m_{N,p,s}}) = \frac{t_0^{p^*}}{p^*}+ O(\varepsilon^{m_{N,p,s}}).
    \end{aligned}
\end{equation*}
Thus from \eqref{eq:phiii},
\begin{equation*}
    \phi_{\lambda,v_\varepsilon}(t_0) \leq \frac{t_0^{p^*}}{p^*}+ O(\varepsilon^{m_{N,p,s}}) -\lambda O(\varepsilon^{\beta_{N,p,q}})-\frac{t_0^{p^*}}{p^*}= O(\varepsilon^{m_{N,p,s}}) - O(\varepsilon^{\beta_{N,p,q}})
\end{equation*}
Thus $\phi_{\lambda,v_\varepsilon}(t_0) < 0$ as  $m_{N,p,s}> \beta_{N,p,q}.$
Therefore, for \( \varepsilon > 0 \) sufficiently small, we have $\phi_{\lambda,v_\varepsilon}(t_0) < 0.$
It follows that \( \lambda_0(v_\varepsilon) < \lambda \) for \( \lambda > 0 \) is arbitrary.
\end{proof}
\begin{rem}
    This is the only lemma in this section where the property \eqref{s15} of $\widehat{M}$ is employed.
\end{rem}

\begin{lem}\label{lem:nontrivial}
Let \eqref{s1} hold, then \(\lambda_0^*\geq 0\). Moreover, if \eqref{s11} holds and \eqref{s1} is strict, then \(\lambda_0^*>0\). Conversely, assuming that \eqref{s15} holds, \(\lambda_0^*>0\) implies that \eqref{s1} is strict.
\end{lem}
\begin{proof}
First we claim that $\lambda_0^*\ge 0.$  If not, then there exists a sequence 
\( \{u_n\}_n \subset X_0(\Omega) \setminus \{0\} \) such that, setting 
\( \lambda_n := \lambda_0(u_n) \), one has
\begin{equation}\label{eq:contr}
-\infty\leq \lim_{n \to \infty} \lambda_n = \lambda_0^* < 0.
\end{equation}
By Corollary~\ref{cor:7.4}, we may assume without loss of generality that $\|u_n\| = 1$ for any $k\geq 1.$
By the definition of \( \lambda_n \), there exists a bounded sequence of positive numbers
\( \{t_n\}_n \), such that
\[
\frac{1}{p}\widehat{M}(t_n^p \|u_n\|^p)
- \frac{t_n^{p^*}}{p^*} \|u_n\|_{p^*}^{p^*}
= \lambda_n \frac{t_n^q\|u_n\|_q^q}{q}
\quad \text{for any } n \geq 1.
\]
Thus, we obtain 
$$\frac{1}{p}\widehat{M}(t_n^p)
- \frac{S^{-\frac{p^*}{p}}}{p^*} t_n^{p^*}
\leq \lambda_n t_n^q\frac{\|u_n\|_q^q}{q}$$
for any $n \geq 1.$ Passing to the limit as \( n \to \infty \) and using \eqref{eq:contr}, we reach a contradiction, and thus the claim follows. 

Next we prove that, $\lambda_0^*> 0$ if $\inf_{t>0}t^{\frac{p^*}{p}}\widehat{M}(t)>S^{-\frac{p^*}{p}} p/p^*$. Let us set 
$$L>\frac{S^{-\frac{p^*}{p}} p}{p^*}$$ 
so that $\inf_{t>0}t^{\frac{p^*}{p}}\widehat{M}(t)\geq L.$ If not, then 
$$\lim_{n \to \infty} \lambda_n = \lambda_0^* = 0,$$
where \( \lambda_n := \lambda_0(u_n) \) and \( \|u_n\| = 1 \) for any \( n \geq 1 \).  Thus, by the definition of \( \lambda_0(u_n) \), there exists a sequence \( \{t_n\}_n \subset (0,\infty) \) such that
\[
\left(L - \frac{S^{-\frac{p^*}{p}}p}{p^*}\right) t_n^{p^*}
\leq \widehat{M}(t_n^p) - \frac{S^{-\frac{p^*}{p}}p \;t_n^{p^*}}{p^*}
\leq \lambda_n t_n^q\|u_n\|_q^q
\quad \text{for any } n \geq 1.
\]
The right-hand side tends to zero as \( n \to \infty \), since \( \lambda_n \to 0 \). Consequently, we deduce that $t_n \to 0$ as $n \to \infty.$ Dividing the previous inequality by \( t_n^p \), we obtain
\[ \frac{\widehat{M}(t_n^p)}{t_n^p}
-  \frac{S^{-\frac{p^*}{p}}p t_n^{p^* - p}}{p^*}
\leq \lambda_n t_n^{q-p} \|u_n\|_q^q.
\]
Passing to the limit as \( n \to \infty \), we arrive at a contradiction with \eqref{s11}.

The converse under the assumption of \eqref{s15} follows immediately from Lemma \ref{lem:7.4}, and hence the proof is complete.
\end{proof}
Now we prove a continuity result, which will be useful for proving the existence of a global minimizer.
\begin{lem}\label{lem:lsc}
Let \eqref{s1} and \eqref{s14} hold. For any sequence \(\{u_n\}_n \subset X_0(\Omega) \) such that $u_n \rightharpoonup u_0$ in $X_0(\Omega),$ and for any sequence \( \{\lambda_n\}_n \subset \mathbb{R} \) with \( \lambda_n \to \lambda \in \mathbb{R} \), it holds that $I_\lambda(u_0) \leq \liminf_{n \to \infty} I_{\lambda_n}(u_0)$.
\end{lem}
\begin{proof}
    Let \(\{u_n\}_n \subset X_0(\Omega)\) be such that \(u_n \rightharpoonup u_0\) in \(X_0(\Omega)\), and set $L := \liminf_{n\to\infty} I_{\lambda_n}(u_n).$ By Lemma \ref{lem:concmp} for \(u_n \rightharpoonup u_0\)  , there exist an at most countable index set \(J\), a family of points \(\{x_j\}_{j\in J} \subset \Omega\), and positive numbers \(\{\mu_j\}_{j\in J}\), \(\{\nu_j\}_{j\in J}\) such that, in the sense of measures, for any $j \in J,$ $S\, \nu_j^{\frac{p}{p^*}} \le \mu_j$ where $J$, $x_j$, $\mu_j$ and $\nu_j$ are defined as in Lemma \ref{lem:concmp}.
Therefore, 
$$L= \frac{1}{p} \widehat{M}(\liminf_{n\to\infty} \|u_n\|^{p})
- \frac{1}{p^*} \liminf_{n\to\infty} \|u_n\|^{p^*}_{p^*}
-  \liminf_{n\to\infty} \frac{\lambda_n}{q} \|u_n\|_q^q .$$
Using \eqref{s1} and \eqref{s14} we derive that
\begin{equation*}
\begin{aligned}
     L&\geq \frac{1}{p} \widehat{M}(\|u_0\|^p +\sum_{j \in J} \mu_j) -\frac{1}{p^*} (|u_0|^{p^*} + \sum_{j\in J} \nu_j)-\frac{\lambda}{q}\|u_0\|_q^q
    \\
    &\geq I_{\lambda}(u_0) + \frac{1}{p} \sum_{j \in J}\widehat{M}( \mu_j) -\frac{1}{p^*}  \sum_{j\in J} \nu_j
    \\
    &\geq I_{\lambda}(u_0) + \frac{S^{-p^*/p}}{p^*} \sum_{j \in J}\mu_j^{p^*/p} -\frac{1}{p^*}  \sum_{j\in J} \nu_j\geq I_\lambda(u_0).
\end{aligned}
\end{equation*}
This concludes the proof.
\end{proof}
Now we look at the existence of a global minimizer.  For this, we consider the minimization problem 
\begin{equation}\label{eq:iilambda}
    \mathcal{I}_{\lambda}=\inf\left\{I_\lambda(u):u\in X_0(\Omega)\right\}.
\end{equation}
\begin{prop}\label{prop:7.7}
Let \eqref{s1}, \eqref{s12} and \eqref{s14} hold true. Then, the infimum in problem \eqref{eq:iilambda} is achieved by some \( u_\lambda \in X_0(\Omega) \). Furthermore, if \( \lambda > \lambda_0^* \), then \( I_\lambda < 0 \) and \( u_\lambda \neq 0 \), whereas if \( \lambda < \lambda_0^* \), then \( I_\lambda = 0 \) and \( u_\lambda = 0 \).
\end{prop}
\begin{proof}
By \eqref{s12}, we get the coercivity of the energy functional
\begin{equation*}
    \begin{aligned}
        I_\lambda(u) &\geq \frac{1}{p}\widehat{M}(\|u\|^p)
- \frac{S^{-\frac{p^*}{p}}}{p^*} \|u\|^{p^*}
- \lambda \|u\|_q^q
\\
&=\|u\|^r \left[
\frac{1}{p} \frac{\widehat{M}(\|u\|^p)}{\|u\|^r}
- \frac{S}{p^*} \|u\|^{p^* - r}
- \lambda \|u\|^{q - r}
\right],
    \end{aligned}
\end{equation*}
where $r$ is defined as in \eqref{s12}.
Similarly to Lemma \ref{lem:lsc} , we guarantee the sequential weak lower semicontinuity of \( I_\lambda \) . Therefore, the infimum \( I_\lambda \) is attained.

To determine the sign of \( I_\lambda \), we use the system \eqref{18}. If \( 0 \leq \lambda < \lambda_0^* \), then for any \( u \in X_0(\Omega) \setminus \{0\} \), one has \( \lambda < \lambda_0(u) \). Hence, 
$$0 = \phi_{\lambda_0(u),u}(t_0(u))
\leq \phi_{\lambda_0(u),u}(1)
< \phi_{\lambda,u}(1)
= I_\lambda(u).$$
Since \( I_\lambda(0) = 0 \), it follows that \( u = 0 \) is the global minimizer. On the other hand, if \( \lambda > \lambda_0^* \), then there exists \( u \in X_0(\Omega) \setminus \{0\} \) such that \( \lambda > \lambda_0(u) \). Consequently 
$$0 = \phi_{\lambda_0(u),u}(t_0(u))
> \phi_{\lambda,u}(t_0(u))
= I_\lambda\big(t_0(u)u\big),$$
which shows that \( I_\lambda \) attains negative values.    
\end{proof}
\begin{prop}\label{prop:7.8}
Let \eqref{s11} hold true and let \eqref{s1} hold strictly. Then,  there exists \( u_{\lambda_0^*} \in X_0(\Omega) \setminus \{0\} \) such that $I_{\lambda_0^*} = I_{\lambda_0^*}(u_{\lambda_0^*}) = 0$ .
\end{prop}
\begin{proof}
Fix a sequence \( \{\lambda_n\}_n \) such that \( \lambda_n \downarrow \lambda_0^* \). By Proposition~\ref{prop:7.7}, for any \( n \) there exists \( u_n \in X_0(\Omega) \setminus \{0\} \) such that $\mathcal{I}_{\lambda_n} = I_{\lambda_n}(u_n) < 0.$ Since \( \lambda_n \downarrow \lambda_0^* \), the coercivity of \( I_{\lambda_0^*} \) implies that the sequence \( \{u_n\}_n \) is bounded in \( X_0(\Omega) \). Hence, up to a subsequence, we may assume that $u_n \rightharpoonup u_{\lambda_0^*}$ in $X_0(\Omega).$
By Lemma~\ref{lem:lsc}, we obtain 
$$I_{\lambda_0^*}(u_{\lambda_0^*})
\leq \liminf_{n \to \infty} I_{\lambda_n}(u_n)
\leq 0.$$
On the other hand, for any \( u \in X_0(\Omega) \setminus \{0\} \), one has \( \lambda_0^* \leq \lambda_0(u) \). Hence,
\[
0 = \phi_{\lambda_0(u),u}(t_0(u))
\leq \phi_{\lambda_0(u),u}(1)
\leq \phi_{\lambda_0^*,u}(1)
= I_{\lambda_0^*}(u),
\]
which implies $\mathcal{I}_{\lambda_0^*} = I_{\lambda_0^*}(u_{\lambda_0^*}) = 0.$

We now prove that \( u_{\lambda_0^*} \neq 0 \). Suppose, by contradiction, that \( u_{\lambda_0^*} = 0 \). Let \( L > S^{-\frac{p^*}{p}}p/p^* \) be such that $\inf_{t>0} \widehat{M}(t)/ t^{\frac{p^*}{p}} \geq L.$ Then, for any \( n \),
\[
\left(L - \frac{S^{-\frac{p^*}{p}}p}{p^*}\right) \|u_n\|^{p^*}
\leq \widehat{M}(\|u_n\|^p) - \frac{S^{-\frac{p^*}{p}}p \;\|u_n\|^{p^*}}{p^*}
\leq \lambda_n t_n^q\|u_n\|_q^q
\quad \text{for any } n \geq 1,
\]
where $t_n$ is corresponding to $u_n.$
The right-hand side tends to zero as \( u_n \to 0 \) in \( L^q(\Omega) \) for \( q < p^* \). Consequently, \( u_n \to 0 \) in \( X_0(\Omega) \). Dividing the above inequality by \( \|u_n\|^p \), we obtain
\[
\frac{\widehat{M}(\|u_n\|^p)}{\|u_n\|^p}
- \frac{S^{-\frac{p^*}{p}} p }{p^*} \|u_n\|^{p^* - p}
\leq \lambda_k \|u_n\|^{q-p}.
\]
Since the right-hand side still tends to zero, passing to the limit yields a contradiction with assumption of \eqref{s11}. Therefore, \( u_{\lambda_0^*} \neq 0 \).
\end{proof}

\begin{proof}[Proof of the Theorem \ref{thm:globalminimizer}]	
The existence of a global minimizer for \( I_\lambda \) follows from the coercivity of the energy functional and the sequential weak lower semicontinuity established in Lemma \ref{lem:lsc}. The remainder of the proof follows from Propositions~\ref{prop:7.7} and~\ref{prop:7.8}.
\end{proof}

\subsection{Nonexistence Result}
We now consider, for any \( u \in X_0(\Omega) \setminus \{0\} \), the following system
\begin{equation}\label{19}
\begin{cases}
\phi'_{\lambda,u}(t) = 0,\\[4pt]
\phi''_{\lambda,u}(t) = 0,\\[4pt]
\phi'_{\lambda,u}(t) = \displaystyle \inf_{s>0} \phi'_{\lambda,u}(s).
\end{cases}
\end{equation}
Similarly to Lemma \ref{lem:7.3}, we get the following lemma.
\begin{lem}
Let \eqref{s1} hold true. Then, for any \( u \in X_0(\Omega) \setminus \{0\} \), system \eqref{19} admits a solution \( (\lambda_1(u), t_1(u)) \), which is uniquely determined with respect to \( \lambda \).
\end{lem}
\begin{lem}\label{lem:7.11}
Let \eqref{s1} hold true. Then, for any \( u \in X_0(\Omega) \setminus \{0\} \), one has $\lambda_1(u) < \lambda_0(u).$
\end{lem}
\begin{proof}
    We argue by contradiction. Suppose that there exists \( u \in X_0(\Omega) \setminus \{0\} \) such that $\lambda_0(u) \leq \lambda_1(u).$ Then, for any \( t \geq 0 \), it holds that $\phi'_{\lambda_0(u),u}(t) \geq \phi'_{\lambda_1(u),u}(t) \geq 0.$ In particular, \( \phi_{\lambda_0(u),u} \) is nondecreasing on \( [0,\infty) \). However, by Lemma~\ref{lem:7.1}, we know that \( \phi_{\lambda_0(u),u}(t) > 0 \) for \( t > 0 \) sufficiently small, that there exists \( t_0 \in (0,\infty) \) such that $\phi_{\lambda_0(u),u}(t_0) = 0,$
and that $\lim_{t \to \infty} \phi_{\lambda_0(u),u}(t) = \infty.$ This contradicts the monotonicity of \( \phi_{\lambda_0(u),u} \), and the proof is complete.
\end{proof}
We define the extremal parameter
\[
\lambda_1^* := \inf_{u \in X_0(\Omega) \setminus \{0\}} \lambda_1(u).
\]
As a consequence of the previous lemma, we have \( \lambda_1^* \leq \lambda_0^* \).
\begin{lem}
Let \eqref{s1} hold true. It holds that $\lambda_0^* = \lambda_0(u_{\lambda_0^*}).$
\end{lem}
\begin{proof}
    By the definition of \( \lambda_0(u) \) and \( \lambda_0^* \), we have
    \begin{equation*}
        \begin{aligned}
            0 = \mathcal{I}_{\lambda_0^*}= I_{\lambda_0^*}(u_{\lambda_0^*})
\geq I_{\lambda_0(u_{\lambda_0^*})}(u_{\lambda_0^*})
= \phi_{\lambda_0(u_{\lambda_0^*}),u_{\lambda_0^*}}(1)
\geq \phi_{\lambda_0(u_{\lambda_0^*}),u_{\lambda_0^*}}(t_0(u_{\lambda_0^*}))= 0.
\end{aligned}
    \end{equation*}
    Consequently, $I_{\lambda_0^*}(u_{\lambda_0^*})=I_{\lambda_0(u_{\lambda_0^*})}(u_{\lambda_0^*}),$ i.e.
    \begin{equation*}
        \begin{aligned}
            \frac{\widehat{M}(\|u_{\lambda_0^*}\|^p)}{p}-\frac{\|u_{\lambda_0^*}\|_{p^*}^{p^*}}{p^*}-\lambda_0^* \|u_{\lambda_0^*}\|_q^q=\frac{\widehat{M}(\|u_{\lambda_0^*}\|^p)}{p}-\frac{\|u_{\lambda_0^*}\|_{p^*}^{p^*}}{p^*}-\lambda_0(u_{\lambda_0^*}) \|u_{\lambda_0^*}\|_q^q
        \end{aligned}
    \end{equation*}
    so that $\lambda_0^* = \lambda_0(u_{\lambda_0^*}).$
\end{proof}
As a consequence of Lemma \ref{lem:7.11} and the preceding lemma, we obtain the following corollary.
\begin{cor}
Let \eqref{s1} hold true. Then, we have $\lambda_1^* < \lambda_0^*.$
\end{cor}
Now we prove our nonexistence result.

\begin{proof}[Proof of the Theorem \ref{thm:nonexistence}]	
Assume $\lambda < \lambda_1^*$. Then, for any $u \in X_0(\Omega) \setminus \{0\}$, we have $\lambda < \lambda_1(u)$. Hence, $\phi'_{\lambda,u}(t) > \phi'_{\lambda_1(u),u}(t) \geq \phi'_{\lambda_1(u),u}\bigl(t_1(u)\bigr) = 0$ for any $t > 0,$ which implies that the energy functional has no nontrivial critical points.
\end{proof}

\begin{rem}
    Using the above computations together with the ideas from \cite{Cunha, FaraciSilva}, Theorems~\ref{thm:globalminimizer} and~\ref{thm:nonexistence} can be extended to a more general perturbation \(f(x,t)\) in place of \(|t|^{q-2}t\), provided that, in the second variable ( uniformly in \(x \in \Omega\) ), \(f(x,t)\) has subcritical growth, is superlinear near the origin, preserves sign in \(t\), and remains positive on some interval \(I \subset (0,\infty)\) .
\end{rem}

 \section*{Acknowledgments}
 \subsubsection*{\textbf{Financial Acknowledgments}}
 Alessio Fiscella is member of {\em Gruppo Nazionale per l'Analisi Ma\-te\-ma\-ti\-ca, la Probabilit\`a e le loro Applicazioni} (GNAMPA) of the {\em Istituto Nazionale di Alta Matematica} (INdAM). Alessio Fiscella realized the manuscript within the auspices of the CNPq project titled \textit{Variational methods for problems with mixed nature and non-standard growth} (303986/2024-7) and of the FAEPEX - PIND project titled \textit{Problems and functionals with non-standard growth} (2583/25).
 Ritabrata Jana acknowledges the financial support of FAPESP–Brazil (Grant No. 2025/13893-0). The research of Vinayak Mani Tripathi is supported by the National Board for Higher Mathematics
Postdoctoral Fellowship, Ref. No: 0204/9(28)/2026-R\&D-II/4850. Vinayak Mani Tripathi is also grateful to the Department of Mathematics, Indian Institute of Science (IISc) Bengaluru, for providing research facilities.
\subsubsection*{\textbf{AI Acknowledgments}}
We used GPT-5.6 Luna Go and Google Gemini to assist with language editing and proofreading, as well as with checking and formatting references. All original ideas, mathematical results, and the underlying mathematical work are the authors’ own. The authors independently carried out, verified, and checked all mathematical arguments and calculations. AI was not used in the development of the strategy, methodology, or substantive ideas presented in the paper.

\begin{thebibliography}{10}

\bibitem{AD}
C.~Alves and Y.~Ding.
\newblock Multiplicity of positive solutions to a $p$-laplacian equation involving critical nonlinearity.
\newblock {\em J. Math. Anal. Appl.}, 279:508–521, 2003.

\bibitem{SMPT}
A.~Ambrosetti and P.~H. Rabinowitz.
\newblock Dual variational methods in critical point theory and applications.
\newblock {\em J. Functional Analysis}, 14:349--381, 1973.

\bibitem{AntoniniCozzi}
C.~A. Antonini and M.~Cozzi.
\newblock Global gradient regularity and a {H}opf lemma for quasilinear operators of mixed local-nonlocal type.
\newblock {\em J. Differential Equations}, 425:342--382, 2025.

\bibitem{Appiloni}
L.~Appolloni, G.~Molica~Bisci, and S.~Secchi.
\newblock On critical {K}irchhoff problems driven by the fractional {L}aplacian.
\newblock {\em Calc. Var. Partial Differential Equations}, 60(6):Paper No. 209, 23, 2021.

\bibitem{AFP15}
G.~Autuori, A.~Fiscella, and P.~Pucci.
\newblock Stationary {K}irchhoff problems involving a fractional elliptic operator and a critical nonlinearity.
\newblock {\em Nonlinear Anal.}, 125:699--714, 2015.

\bibitem{peral}
J.~G. Azorero and I.~P. Alonso.
\newblock Multiplicity of solutions for elliptic problems with critical exponent or with a nonsymmetric term.
\newblock {\em Trans. Amer. Math. Soc.}, 323(2):877--895, 1991.

\bibitem{CPDE}
S.~Biagi, S.~Dipierro, E.~Valdinoci, and E.~Vecchi.
\newblock Mixed local and nonlocal elliptic operators: regularity and maximum principles.
\newblock {\em Comm. Partial Differential Equations}, 47 (3):585–629, 2022.

\bibitem{BNODEA}
S.~Biagi, S.~Dipierro, E.~Valdinoci, and E.~Vecchi.
\newblock A brezis-nirenberg type result for mixed local and nonlocal operators.
\newblock {\em NoDEA. Nonlinear Differ. Equ. Appl.}, 32(4), 2025.

\bibitem{BVABC}
S.~Biagi and E.~Vecchi.
\newblock On the existence of a second positive solution to mixed local-nonlocal concave-convex critical problems.
\newblock {\em Nonlinear Anal.}, 256:Paper No. 113795, 27, 2025.

\bibitem{BFL19}
Z.~Binlin, A.~Fiscella, and S.~Liang.
\newblock Infinitely many solutions for critical degenerate {K}irchhoff type equations involving the fractional {$p$}-{L}aplacian.
\newblock {\em Appl. Math. Optim.}, 80(1):63--80, 2019.

\bibitem{BM}
A.~Biswas and M.~Modasiya.
\newblock Mixed local-nonlocal operators: maximum principles, eigenvalue problems and their applications.
\newblock {\em J. Anal. Math.}, 156(1):47--81, 2025.

\bibitem{BCD25}
N.~Biswas, S.~Chakraborty, and P.~Das.
\newblock Mixed local-nonlocal equations with critical nonlinearity on $\mathbb{R}^n$ : Non-existence, existence, and multiplicity of positive solutions.
\newblock {\em arXiv preprint arXiv:2510.15507}, 2025.

\bibitem{BSM22}
S.~Buccheri, J.~V. da~Silva, and L.~H. de~Miranda.
\newblock A system of local/nonlocal {$p$}-{L}aplacians: the eigenvalue problem and its asymptotic limit as {$p\to\infty$}.
\newblock {\em Asymptot. Anal.}, 128(2):149--181, 2022.

\bibitem{CP16}
M.~Caponi and P.~Pucci.
\newblock Existence theorems for entire solutions of stationary {K}irchhoff fractional {$p$}-{L}aplacian equations.
\newblock {\em Ann. Mat. Pura Appl. (4)}, 195(6):2099--2129, 2016.

\bibitem{Cunha}
G.~Cunha, F.~Faraci, and K.~Silva.
\newblock On a perturbed critical p-kirchhoff-type problem.
\newblock {\em arXiv preprint arXiv:2305.08964}, 2023.

\bibitem{jdemixed}
J.~V. da~Silva, A.~Fiscella, and V.~A.~B. Viloria.
\newblock Mixed local-nonlocal quasilinear problems with critical nonlinearities.
\newblock {\em J. Differential Equations}, 408:494--536, 2024.

\bibitem{DeGiov}
M.~Degiovanni and S.~Lancelotti.
\newblock Linking solutions for p-laplace equations with nonlinearity at critical growth.
\newblock {\em Journal of Functional Analysis}, 256(11):3643--3659, 2009.

\bibitem{Dhanya}
R.~Dhanya, J.~Giacomoni, and R.~Jana.
\newblock Multiplicity results for mixed local nonlocal equations with indefinite concave-convex type nonlinearity.
\newblock {\em arXiv preprint arXiv:2503.00365}, 2025.

\bibitem{DPV12}
E.~Di~Nezza, G.~Palatucci, and E.~Valdinoci.
\newblock Hitchhiker's guide to the fractional {S}obolev spaces.
\newblock {\em Bull. Sci. Math.}, 136(5):521--573, 2012.

\bibitem{FaraciSilva}
F.~Faraci and K.~Silva.
\newblock On the {B}rezis-{N}irenberg problem for a {K}irchhoff type equation in high dimension.
\newblock {\em Calc. Var. Partial Differential Equations}, 60(1):Paper No. 22, 33, 2021.

\bibitem{FBS}
G.~Figueiredo, G.~M. Bisci, and R.~Servadei.
\newblock The effect of the domain topology on the number of solutions of fractional laplace problems.
\newblock {\em Calc. Var. Partial Differ. Equ.}, 57 (4), (2018) 103.

\bibitem{FANA}
A.~Fiscella.
\newblock A fractional {K}irchhoff problem involving a singular term and a critical nonlinearity.
\newblock {\em Adv. Nonlinear Anal.}, 8(1):645--660, 2019.

\bibitem{AV}
A.~Fiscella and E.~Valdinoci.
\newblock A critical {K}irchhoff type problem involving a nonlocal operator.
\newblock {\em Nonlinear Anal.}, 94:156--170, 2014.

\bibitem{ZAMP}
M.~F. Furtado, L.~D. de~Oliveira, and J.~P.~P. da~Silva.
\newblock Multiple solutions for a {K}irchhoff equation with critical growth.
\newblock {\em Z. Angew. Math. Phys.}, 70(1):Paper No. 11, 15, 2019.

\bibitem{Peral87}
J.~García~Azorero and I.~Peral~Alonso.
\newblock Existence and nonuniqueness for the p-laplacian.
\newblock {\em Communications in Partial Differential Equations}, 12(12):126--202, 1987.

\bibitem{kirchhoff}
G.~Kirchhoff.
\newblock {\em Mechanik}.
\newblock Teubner, Leipzig, 1883.

\bibitem{Lions}
J.-L. Lions.
\newblock On some questions in boundary value problems of mathematical physics.
\newblock In {\em North-Holland Mathematics Studies}, volume~30, pages 284--346. Elsevier, 1978.

\bibitem{naimen}
D.~Naimen.
\newblock Positive solutions of {K}irchhoff type elliptic equations involving a critical {S}obolev exponent.
\newblock {\em NoDEA Nonlinear Differential Equations Appl.}, 21(6):885--914, 2014.

\bibitem{Nai15}
D.~Naimen.
\newblock On the {B}rezis-{N}irenberg problem with a {K}irchhoff type perturbation.
\newblock {\em Adv. Nonlinear Stud.}, 15(1):135--156, 2015.

\bibitem{DSHD}
D.~Naimen and M.~Shibata.
\newblock Two positive solutions for the {K}irchhoff type elliptic problem with critical nonlinearity in high dimension.
\newblock {\em Nonlinear Anal.}, 186:187--208, 2019.

\bibitem{PAO10}
K.~Perera, R.~P. Agarwal, and D.~O'Regan.
\newblock {\em Morse theoretic aspects of {$p$}-{L}aplacian type operators}, volume 161 of {\em Mathematical Surveys and Monographs}.
\newblock American Mathematical Society, Providence, RI, 2010.

\bibitem{PSY16}
K.~Perera, M.~Squassina, and Y.~Yang.
\newblock Bifurcation and multiplicity results for critical {$p$}-{L}aplacian problems.
\newblock {\em Topol. Methods Nonlinear Anal.}, 47(1):187--194, 2016.

\bibitem{PV}
P.~Pucci and V.~t.~D. R\u{a}dulescu.
\newblock Progress in nonlinear {K}irchhoff problems [{E}ditorial].
\newblock {\em Nonlinear Anal.}, 186:1--5, 2019.

\bibitem{rabinowitz1986}
P.~H. Rabinowitz.
\newblock {\em Minimax Methods in Critical Point Theory with Applications to Differential Equations}, volume~65 of {\em CBMS Regional Conference Series in Mathematics}.
\newblock American Mathematical Society, Providence, RI, 1986.

\bibitem{Opuscula}
V.~M. Tripathi.
\newblock Multiplicity result for mixed local and nonlocal {K}irchhoff problems involving critical growth.
\newblock {\em Opuscula Math.}, 45(4):523--542, 2025.

\bibitem{WXZ18}
L.~Wang, K.~Xie, and B.~Zhang.
\newblock Existence and multiplicity of solutions for critical {K}irchhoff-type {$p$}-{L}aplacian problems.
\newblock {\em J. Math. Anal. Appl.}, 458(1):361--378, 2018.

\bibitem{mpt}
M.~Willem.
\newblock {\em Minimax Theorems}.
\newblock Progress in Nonlinear Differential Equations and Their Applications. Birkh{"a}user, Basel, 1996.

\bibitem{XZZ17}
M.~Xiang, B.~Zhang, and X.~Zhang.
\newblock A nonhomogeneous fractional {$p$}-{K}irchhoff type problem involving critical exponent in {$\mathbb{R}^N$}.
\newblock {\em Adv. Nonlinear Stud.}, 17(3):611--640, 2017.

\end{thebibliography}

    \end{document}